\documentclass{article}

\usepackage{graphicx,url,float}
\usepackage[colorlinks=true, linkcolor=blue, citecolor=teal, urlcolor=magenta]{hyperref}

\usepackage{xcolor}
\definecolor{royalblue}{RGB}{65,105,225}
\definecolor{salmon}{RGB}{250,128,114}
\definecolor{palegreen3}{RGB}{124,205,124}

\usepackage{tikz}
\usetikzlibrary{arrows.meta,shapes.geometric}

\usepackage{amsfonts,amssymb,amsmath,amsthm}
\usepackage{mathtools,mathrsfs}
\usepackage[normalem]{ulem}

\newtheorem{theorem}{Theorem}

\newtheorem{proposition}[theorem]{Proposition}
\newtheorem{corollary}[theorem]{Corollary}

\theoremstyle{definition}
\newtheorem{definition}{Definition}
\newtheorem{remark}[definition]{Remark}

\numberwithin{equation}{section}

\newcommand{\R}{\ensuremath{\mathbb{R}}}
\newcommand{\T}{\ensuremath{\mathbb{T}}}
\newcommand{\Z}{\ensuremath{\mathbb{Z}}}

\date{}
\begin{document}

\title{Rotating Eights II: The Curious Case of $\Gamma_2$}

\author{
R. Calleja
\thanks{IIMAS, Universidad Nacional Aut\'{o}noma de M\'{e}xico, M\'{e}xico D.F., M\'{e}xico. {\tt calleja@mym.iimas.unam.mx}.}
\and
A. Chenciner
\thanks{LTE, Observatoire de Paris PSL \& Université Paris Cité.  {\tt alain.chenciner@obspm.fr}.}
\and
J. Fejoz
\thanks{LTE, Observatoire de Paris PSL \& Ceremade, Université Paris Dauphine PSL. {\tt jacques.fejoz@obspm.fr}.}
\and
O. Hénot
\thanks{National Taiwan University, Department of Mathematics, Taipei, Taiwan. {\tt olivierhenot@ntu.edu.tw}.}
}

\maketitle

\hangindent=5.5cm\hangafter =-10 \noindent{To our friend Carles Sim\'o, master\\   of choreographies, with admiration}

\begin{abstract}
Three families of relative periodic solutions, two spatial $\Gamma_1, \Gamma_2$ and one planar $\Gamma_3$, bifurcate out of the Eight solution of the equal-mass three-body problem \cite{CFM}.
The first one, $\Gamma_1$, also named $P_{12}$ by its discoverer Christian Marchal \cite{Ma}, connects the Eight to the Lagrange equilateral solution; evidence was found in \cite{CF} and its global existence was proved in \cite{CG-AHLM-J}.
Up to now, the global fate of the $\Gamma_2$ family was unclear.
We show that it continues into a family which connects two Eights lying in orthogonal planes and meets the $\Gamma_1$ family at some middle point.
Finally, we depict the invariant submanifolds without boundary which $\Gamma_1$ and $\Gamma_2$ define in the phase space after continuation under symmetries with respect to the coordinate planes.

\medskip
{\raggedright\noindent\textbf{Key words:} \mbox{three body problem}, \mbox{figure eight choreography}, \mbox{symmetry-breaking bifurcation}, \mbox{computer-assisted proof}\par}

\smallskip
{\raggedright\noindent\textbf{MSC2010:} 70F07, 37J20, 37J45, 37C80, 65G40\par}
\end{abstract}

%\tableofcontents

\section{Introduction}

In the equal-mass three-body problem, the Lagrange relative equilibrium $L$ and the Figure Eight solution $E$ are choreographies in the plane.
It is remarkable that these two solutions are siblings in space, since $L$ and $E$ belong to a Lyapunov family of one another, through the so-called $P_{12}$ family, whose (nonplanar) members are all $\Gamma_1$-symmetric for some group $\Gamma_1$ isomorphic to $D_6$.
Yet there is a subtlety in this assertion, since the Lagrange solution must be seen in a retrograde frame rotating once per period to become $\Gamma_1$-symmetric.

A family with these symmetries connecting $L$ to $E$ was proved to exist in~\cite{CG-AHLM-J}; although its global uniqueness is not proved, we identify it with both $P_{12}$ (defined near $L$) and $\Gamma_1$ (defined near $E$), and henceforth only speak of the $\Gamma_1$ family.
Members of the $\Gamma_1$ family are relative choreographies, i.e.\ choreographies modulo rotations, i.e.\ choreographies in some adequate rotating frame of reference.
There are countably many such frames (assuming they rotate with constant velocity), but some choices display a richer symmetry group than others, and a given frame choice for one orbit induces a unique continuous choice for the whole family.

$L$ has only one other Lyapunov family, consisting of self-similar solutions, parametrized by the eccentricity and ending in the total collision solution~\cite{CFflow}.
On the other hand, $E$ has two other Lyapunov families (in the sense of families of relative periodic orbits bifurcating out of $E$), with symmetry groups $\Gamma_2$ and $\Gamma_3$ also isomorphic to $D_6$.
The $\Gamma_3$ family is planar and early work of H\'enon~\cite{H} suggests that it leads to binary collisions.
This paper aims at determining the global fate of the $\Gamma_2$ family, which turns out to be remarkable as well: the $\Gamma_2$ family is compact and meets the $\Gamma_1$ family at some spatial, relative choreography, which we call $B$ (for bifurcation):

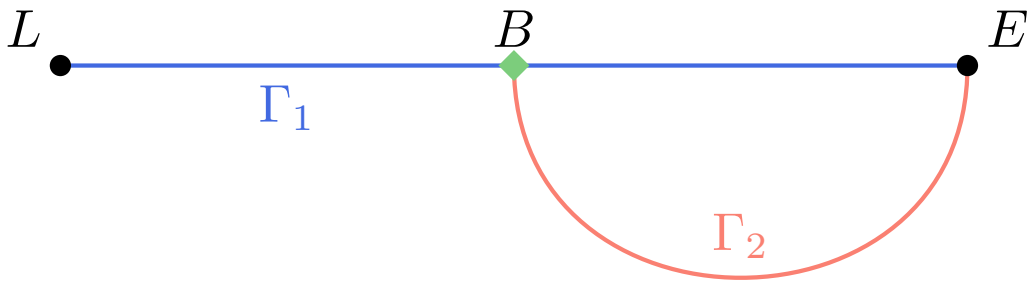
\begin{figure}[H]
  \centering
  \begin{tikzpicture}[>=Latex]

    % Endpoints and midpoint
    \coordinate (L) at (0,0);
    \coordinate (E) at (6,0);
    \coordinate (B) at (3,0);

    % Straight horizontal segment
    \draw[thick,royalblue] (L) -- (E) node[pos=0.25,below,royalblue] {$\Gamma_1$};

    % Loop from E back to the middle node B
    \draw[thick,salmon] (E) to[out=-90,in=-90,looseness=1.6]
    node[pos=0.5,above,salmon] {$\Gamma_2$} (B);

    % Nodes
    \fill (L) circle (2pt) node[above left]  {$L$};
    \fill (E) circle (2pt) node[above right] {$E$};
    \node[diamond, fill=palegreen3, minimum width=6pt, minimum height=6pt, inner sep=0pt] at (B) {};
    \node[above,black] at (B) {$B$};

  \end{tikzpicture}
  \caption{There are two families of relative choreographies between $B$ and $E$}
  \label{fig:reduced-picture}
\end{figure}

Already in Section~7 of~\cite{CFM}, it was noted that there is a member of the $\Gamma_1$ family for which two modulus-one eigenvalues become equal to $1$.
% Besides, this family can be identified with the family of minimax solutions found in~\cite{ABT}.

In order to explain why the full picture has evaded discovery for more than $20$ years, note that $L$ is a fixed point and $E$, having zero angular momentum, lies at the singular locus of the space reduced by rotational symmetries, so that their continuations are more easily looked for in the non-reduced phase space, in rotating coordinates.
The $\Gamma_1$ family is usually described starting with $L$ in a retrograde frame which rotates once per period (the frame displaying the $\Gamma_1$ symmetry).
By following the $\Gamma_1$ branch to $B$, and then the $\Gamma_2$ branch to $E$, the frame rotates nontrivially and $E$ appears as a disguised, spatial orbit.
By which line of reasoning should one check what this orbit looks like in a frame making $3/2$ full rotations less per period?
Yet it is in such a frame that the orbit becomes $\Gamma_2$ symmetric and planar, and turns out to be an Eight of twice the initial period, lying ``horizontally''.
That this frame is forced, and that the period has to be halved, is explained in Proposition~\ref{choreo}.

In the appropriate rotating frame, symmetry considerations show the only way in which $\Gamma_2$ can meet $\Gamma_1$ at $B$, as detailed in Sections~\ref{sec:symmetries} and~\ref{sec:bifurcation}.
These arguments are purely geometrical, and showing that $B$ does exist requires numerics.
As a matter of fact, computations have always been close to the study of choreographies, see notably the work of Sim\'o~\cite{Simo01, Simo02}, or~\cite{CG-ALM-J} where the authors followed numerically the path from $L$ to $E$ through $\Gamma_2$.
On the rigorous side, Arioli, Barutello and Terracini~\cite{ABT} had already obtained, by a computer-assisted proof, a branch of mountain pass solutions for angular velocities in $[1,2]$, continued from a solution found numerically at the angular velocity $3/2$.
Their numerical computations moreover indicated that this branch starts from the $P_{12}$ family at an angular velocity close to $0.94$.
This result fell short of the full picture on two counts: $(i)$ their proved branch does not reach the bifurcation point $B$ and $(ii)$, which came to us as a surprise, the solution at $3/2$, a spatial curve in the rotating frame, was not recognized as an Eight in the inertial frame.

Here we settle the remaining existence question of the entire branch, thereby completing the global description of $\Gamma_2$.
We employ a global rigorous continuation strategy based on the functional analytic setting of~\cite{BH}.
To desingularize the problem at $B$, we introduce blow-up coordinates which exploit the fact that $B$ is a symmetry-breaking bifurcation.
Indeed, two branches of $\Gamma_2$ meet at $B$, exchanged by the symmetry of $\Gamma_1$ which is broken there.
In these coordinates, they become a single regular branch of zeros of a map $F$, and the problem takes the form $F(\chi)=0$, akin to that of~\cite{CG-AHLM-J}.
A single proof then yields the entire branch, from $E$ all the way up to and including $B$, without having to verify the non-degeneracy conditions arising in a Lyapunov--Schmidt reduction at $B$~\cite{CR, K}.

The paper is organized as follows.
Section~\ref{sec:symmetries} describes the symmetry groups and the frames in which the families are considered.
Section~\ref{sec:bifurcation} shows that the two $\Gamma_2$ families, seen in a suitable frame, are exchanged by a symmetry of $\Gamma_1$, and states Theorem~\ref{thm:Omega_bif} on the bifurcation of $\Gamma_2$ from $\Gamma_1$ at $B$.
Section~\ref{sec:action} discusses the behaviour of the action near the bifurcation, Section~\ref{sec:global} describes the global families and their topology, and Section~\ref{sec:numerics} contains the computer-assisted proof of Theorem~\ref{thm:Omega_bif}.

\paragraph{Software resources.}
The computer-assisted part of the proof (see Section~\ref{sec:numerics}) is implemented in Julia~\cite{Julia}.
Interval arithmetic is provided by the library IntervalArithmetic.jl~\cite{IA}, and the sequence spaces, operators and bounds entering the contraction argument are handled with RadiiPolynomial.jl~\cite{RP}.
The code which carries out all the verifications is available at~\cite{CODE}.

\begin{remark}[Choreographic lattice]\label{r:chlattice}
Denote by $e^{i \varphi}$ the rotation of angle $\varphi$ about the $Oz$ axis, the angle being taken in the universal cover $\R$ of $SO(2)$.
Let $\rho=(\rho_1,\rho_2,\rho_3)$ be the motion of the three bodies in the inertial frame, and assume that it is a relative choreography, i.e.\ that it becomes a choreography in some rotating frame.
The intrinsic object attached to $\rho$ is its \emph{choreographic lattice}
\begin{equation*}
\Lambda^{\mathrm{ch}}_\rho=\bigl\{(h,\varphi)\in\R^2\;\big|\;\exists\,\alpha\in\mathfrak S_3,\ \forall t,\ \rho(t+h)=e^{i\varphi}\,(\alpha\cdot \rho)(t)\bigr\},
\end{equation*}
where $\mathfrak S_3$ acts by permuting the bodies; requiring $\alpha=\mathrm{id}$ defines the lattice $\Lambda_\rho$, a subgroup of index $3$ for the relative choreographies considered here.
Both contain the vector $\beta=(0,2\pi)\in\R^2$, which corresponds to a full turn.
Unless $\rho$ is a relative equilibrium, or is mapped to itself by a rotation about $Oz$ composed with a permutation, one has $\Lambda^{\mathrm{ch}}_\rho =\Z c\oplus\Z\beta$, where $c=(h_0,\varphi_0)$ is an element with minimal positive time component $h_0$.
The lattice can be thought of as the first homology group of the invariant torus swept out by the rotations of $\rho$ about $Oz$.

This lattice does not depend on any choice of frame.
If $\xi(t)=e^{i\Omega t}\,\rho(t)$ describes $\rho$ in the frame rotating with angular velocity $-\Omega$ about $Oz$, then $\xi(t+h)=(\alpha\cdot\xi)(t)$ for all $t$ if and only if $(h,-\Omega h)\in\Lambda^{\mathrm{ch}}_\rho$ with associated permutation $\alpha$.
Changing the frame thus amounts to the shear $(h,\varphi)\mapsto(h,\varphi+\Omega h)$, and the countably many frames in which $\xi$ is a choreography with a given step differ by multiples of $\beta$, i.e.\ by an integer number of turns per step.

However, to visualize the choreographies and to fix the group action under which they are invariant, a frame has to be chosen.
We shall simply choose, along each family, a frame rotating uniformly about $Oz$ with an angular velocity depending continuously on the member.
For the $\Gamma_2$ families, Proposition~\ref{choreo} shows that adding three half-turns per half-period is the smallest change of frame which makes them choreographies of half their period.
\end{remark}

\section{Symmetries}\label{sec:symmetries}

\begin{figure}[ht]
  \begin{center}
    \includegraphics[scale=0.75]{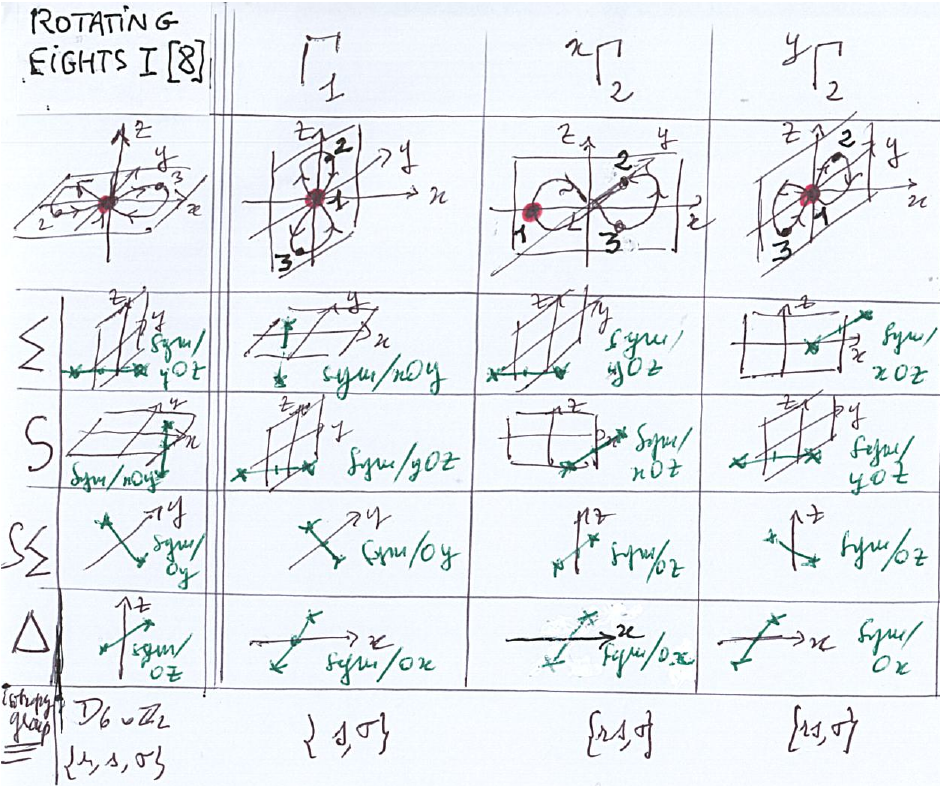}
    \caption{Symmetries.}
    \label{fig:symmetries}
  \end{center}
\end{figure}

We shall consider two local families ${^x\Gamma_2}$ and ${^y\Gamma_2}$ which differ by the position of the initial Eight and by the position of the three bodies at time $0$.
We speak of ``lazy Eights'' because they lean on their side as an $\infty$ sign (Figure~\ref{fig:symmetries}).

We shall also consider the $\Gamma_1$ family starting with the Eight in the vertical plane $yOz$, which differs from the choice in \cite{CFM} where it lies in the $xOy$ plane.

The families were given the name of their maximal symmetry group $\Gamma_1$ or $\Gamma_2$, isomorphic to $D_6$, and generated by two generators, $s$ and $\sigma$ in the first case, $rs$ and $\sigma$ in the second.
The generators act as follows on a configuration $\xi(t)=\bigl(\xi_1(t), \xi_2(t), \xi_3(t)\bigr)$ of three bodies:
\begin{equation}\label{eq:generators}
\left\{
\begin{aligned}
s\cdot\xi(t)&=\Biggl(\Sigma\cdot\xi_3(t-\frac{T}{6}),\Sigma\cdot\xi_1(t-\frac{T}{6}), \Sigma\cdot\xi_2(t-\frac{T}{6})\Biggr),\\
\sigma\cdot\xi(t)&=\bigl(\Delta\cdot\xi_1(-t), \Delta\cdot\xi_3(-t), \Delta\cdot\xi_2(-t)\bigr),\\
r\cdot\xi(t)&=\bigl(S\cdot\xi_1(t), S\cdot\xi_2(t), S\cdot\xi_3(t)\bigr),
 \end{aligned}
\right.
\end{equation}
hence
\begin{equation}
rs\cdot\xi(t)=\Biggl(S\Sigma\cdot\xi_3(t-\frac{T}{6}),S\Sigma\cdot\xi_1(t-\frac{T}{6}), S\Sigma\cdot\xi_2(t-\frac{T}{6})\Biggr).
\end{equation}

The reader should be careful to observe that the definition of the isometries $\Sigma,S,\Delta$ changes depending on the various configurations $\Gamma_1, {^x\Gamma_2}, {^y\Gamma_2}$ as reported in Figure~\ref{fig:symmetries}.
For both types of lazy Eights, the definition of the isometries $S\Sigma$ and $\Delta$ is the same: $S\Sigma$ is the symmetry with respect to the $Oz$ line, and $\Delta$ is the symmetry with respect to the $Ox$ line.
Indeed:

\smallskip

{\bf 1)} For the first type, the family begins in the inertial frame with the Eight lying in the $xOz$ plane and $Oz$ being the axis of rotation of the frames.
With respect to the notations of \cite{CFM} this means exchanging the roles of the axes $Oy$ and $Oz$ in the definitions of $r$ and $s$.
Moreover, in \cite{CFM} $\xi_1(0)$ had been supposed to lie at the double point of the Eight while here we suppose that $\xi_1(0)$ lies at the intersection point of the Eight with the $x$ axis (see Figure~\ref{fig:symmetries}).
This implies replacing $Oy$ by $Ox$ in the definition of $\Delta$.

\smallskip

{\bf 2)} For the second type, the family begins in the inertial frame with the Eight lying in the $yOz$ plane and $Oz$ being the axis of rotation of the frames, $\xi_1(0)$ lying as in \cite{CFM} at the double point of the Eight.
With respect to the notations of \cite{CFM} this means only exchanging the roles of the axes $Ox$ and $Oz$ in the definitions of $r$ and $s$ which explains why the action of the symmetry group is the same as in the first case.

\goodbreak

Furthermore, we change the ordering of the bodies in the choreographies ${^x\Gamma_2}$ and ${^y\Gamma_2}$, namely exchanging the labels of bodies 2 and 3, for reasons that will become clear in the next section.
This only affects the action of $s$ as follows:
\begin{equation}
s\cdot\xi(t)=\Biggl(\Sigma\cdot\xi_2(t-\frac{T}{6}),\Sigma\cdot\xi_3(t-\frac{T}{6}), \Sigma\cdot\xi_1(t-\frac{T}{6})\Biggr), \qquad \text{for $\xi$ in ${^x\Gamma_2},{^y\Gamma_2}$.}
\end{equation}
%

%\noindent {\bf Notation.} We call the two local families respectively $^x\Gamma_2$ and $^y\Gamma_2$.

%\begin{center}
% \includegraphics[scale=0.9]{fig1}
%
%Figure 2: The $^x\Gamma_2$ family.
%\end{center}
%
%\begin{center}
% \includegraphics[scale=1]{fig1bis}
%
%Figure 3: The $^y\Gamma_2$ family.
%\end{center}
%

\section{The bifurcation}\label{sec:bifurcation}

The results of this section show that each of the two families $({^x\Gamma_2})^{3/2}$ and $({^y\Gamma_2})^{3/2}$ bifurcates at the same point from the $\Gamma_1$ family.

We begin by characterizing the periodic and choreographic motion for members of ${^x\Gamma_2}$ or ${^y\Gamma_2}$ in a rotating frame.

\begin{definition}\label{def:frame32}
We shall call respectively $({^x\Gamma_2})^{3/2}$ and $({^y\Gamma_2})^{3/2}$ the two families ${^x\Gamma_2}$ and ${^y\Gamma_2}$ considered in a moving frame where a rotation accomplishing three half turns around the $Oz$ axis in the negative\footnote{This choice is made in order to compare with the $\Gamma_1$ family we have chosen. The opposite choice would lead to similar results.} direction during the half period $T/2$ has been added to the original rotation.
We denote by $(\Gamma_2)^{3/2}$ the union of the two families $({^x\Gamma_2})^{3/2}$ and $({^y\Gamma_2})^{3/2}$.
\end{definition}

\begin{proposition}\label{choreo}
Let $\xi$ be a member of ${^x\Gamma_2}$ or ${^y\Gamma_2}$, with $T=4\pi$, and assume that if a rotation $R$ about $Oz$ and a permutation $\alpha$ of the bodies satisfy $R\,(\alpha\cdot\xi)(t)=\xi(t)$ for all $t$, then $R=\mathrm{Id}$ and $\alpha=\mathrm{id}$.
For $\kappa\in\R$, let
\begin{equation*}
\hat\xi^\kappa_j(t)=e^{i\kappa t}\xi_j(t),\qquad j=1,2,3,
\end{equation*}
be the same motion described in the frame obtained by adding to the $\Gamma_2$ frame a uniform rotation of angular velocity $-\kappa$ about $Oz$ (here $e^{i\theta}$ denotes the rotation by angle $\theta$ about $Oz$).
Then:
\begin{enumerate}
\item[(i)] $\hat\xi^\kappa$ is $T/2$-periodic if and only if $\kappa\in\frac12+\Z$;
\item[(ii)] $\hat\xi^\kappa$ is a choreography of period $T/2$ if and only if $\kappa\in\frac32+3\Z$.
\end{enumerate}
In particular, the frames of Definition~\ref{def:frame32} correspond to $\kappa=\frac32$ and thus are the slowest ones in which the members of ${^x\Gamma_2}$ and ${^y\Gamma_2}$ become choreographies of half their period: $({^x\Gamma_2})^{3/2}$ and $({^y\Gamma_2})^{3/2}$ are $T/2$-periodic choreographies which, if considered during the original period $T$, are travelled twice.
\end{proposition}

\begin{proof}
Let $c\cdot\xi=(\xi_2,\xi_3,\xi_1)$.
For $\hat\xi^\kappa$, the generators act by
\begin{equation*}
\left\{
\begin{aligned}
rs\cdot\hat\xi^\kappa(t)&=\left(A\cdot \hat\xi^\kappa_2(t-\frac{T}{6}), A\cdot  \hat\xi^\kappa_3(t-\frac{T}{6}), A\cdot  \hat\xi^\kappa_1(t-\frac{T}{6})\right),\\
\sigma\cdot\hat\xi^\kappa(t)&=\left(B \cdot \hat\xi^\kappa_1(-t), B\cdot \hat\xi^\kappa_3(-t), B\cdot  \hat\xi^\kappa_2(-t)\right),
 \end{aligned}
 \right.
\end{equation*}
where
\begin{equation*}
A=e^{i\kappa t}S\Sigma\, e^{-i\kappa(t-T/6)}=e^{i(\pi+\kappa T/6)},\qquad
B=e^{i\kappa t}\Delta\, e^{-i\kappa(-t)}=\Delta,
\end{equation*}
because $S\Sigma$, the symmetry with respect to the $Oz$ line, is the rotation $e^{i\pi}$, while $\Delta$, the symmetry with respect to the $Ox$ line, satisfies $\Delta e^{i\theta}=e^{-i\theta}\Delta$.
Hence $\sigma$ keeps its form in every frame, and the $rs$-invariance of $\xi$ reads
\begin{equation}\label{eq:rskappa}
\hat\xi^\kappa\bigl(t+\tfrac T6\bigr)=A\,\bigl(c\cdot\hat\xi^\kappa\bigr)(t)\qquad\text{for all }t.
\end{equation}
Iterating \eqref{eq:rskappa} three times gives $\hat\xi^\kappa(t+T/2)=A^3\hat\xi^\kappa(t)$, with $A^3=e^{i(3\pi+\kappa T/2)}=e^{i(\pi+2\pi\kappa)}$.
Since rotations about $Oz$ commute, a rotation maps $\hat\xi^\kappa(t)$ to itself for all $t$ if and only if it does so for $\xi(t)$; by hypothesis, $\hat\xi^\kappa$ is thus $T/2$-periodic if and only if $A^3=\mathrm{Id}$, i.e.\ $\kappa\in\frac12+\Z$, which is (i).

If $\kappa\in\frac32+3\Z$, then $\kappa T/6=2\pi\kappa/3\in\pi+2\pi\Z$, so that $A=\mathrm{Id}$ and \eqref{eq:rskappa} is a choreography relation with step $T/6$: $\hat\xi^\kappa$ is a choreography of period $T/2$.
Conversely, if $\hat\xi^\kappa$ is a choreography of period $T/2$, there is a $3$-cycle $\alpha'$ such that $\hat\xi^\kappa(t+T/6)=(\alpha'\cdot\hat\xi^\kappa)(t)$ for all $t$.
Comparing with \eqref{eq:rskappa}, and since permutations commute with rotations, we get $A^{-1}\bigl((c^{-1}\alpha')\cdot\hat\xi^\kappa\bigr)(t)=\hat\xi^\kappa(t)$ for all $t$.
By hypothesis $A=\mathrm{Id}$, i.e.\ $\kappa T/6\in\pi+2\pi\Z$, i.e.\ $\kappa\in\frac32+3\Z$, which proves (ii).
\end{proof}

\begin{remark}
%For $\kappa=\pm\frac12$, the members of $^x\Gamma_2$ and $^y\Gamma_2$ are $T/2$-periodic but only relative choreographies: \eqref{eq:rskappa} holds with $A$ the rotation by $\mp2\pi/3$.
Hence for $\kappa=\pm\frac12$, $\hat\xi^\kappa$ is $T/2$-periodic but not a choreography since~\eqref{eq:rskappa} holds with $A$ the rotation by $\mp2\pi/3$, so that after the time $T/6$ the bodies are cyclically permuted only up to a third of a turn.

Additionally, in the context of Remark~\ref{r:chlattice}, the $rs$-invariance of $\xi(t)=e^{i\omega t}\rho(t)$ says that (in the $\Gamma_2$ frame), after the time $T/6$, the bodies are cyclically permuted and the configuration is rotated by a half turn.
Therefore, since the $\Gamma_2$ frame itself turns by $-\omega T/6$ during this time, the configuration $\rho$ is, after the time $T/6$, cyclically permuted and rotated by $\pi-\omega T/6$ in the inertial frame: $(T/6,\pi-\omega T/6)\in\Lambda^{\mathrm{ch}}_\rho$.
In the frame of $\hat\xi^\kappa$ this angle becomes $\pi+\kappa T/6$, and Proposition~\ref{choreo}~(ii) says that it vanishes modulo $2\pi$ exactly when $\kappa\in\frac32+3\Z$.
%In the language of Remark~\ref{r:chlattice}, the $rs$-invariance of $\xi$ expresses that {\color{red}$(T/6,\pi-\omega T/6)$ belongs to the choreographic lattice of $\xi(t)=e^{i\omega t}\rho(t)$; for the lazy Eight ($\omega=0$), this is the generator $c$ of Remark~\ref{r:chlattice}.}
\end{remark}

%\noindent {\bf Remark.}
%
%The symmetries described in \cite{CFM} depend on the fact that $\xi_1(0)$ had been supposed to lie at the double point of the Eight. In the present paper we suppose that $\xi_1(0)$ lies at the intersection point of the Eight with the $x$ axis (see Figure~\ref{fig:symmetries}). In the rotating frame this moves the whole choreography by the amount of rotation of the frame during a time equal to the quarter $\pi$ of the period $4\pi$ of the Eight, that is  $e^{\pm\frac{3\pi}{2}}=\pm \frac{\pi}{2}$.
%
%This changes the $\sigma$ symmetry into
%$$\sigma'\cdot\eta(t)=\left(X\cdot r_1(-t), X\cdot  r_3(-t),X\cdot  r_2(-t)\right),$$
%where $X$ is the symmetry with respect to the $Ox$ line.
%\medskip

\begin{proposition}\label{prop:symmetry_rotGamma2}
The symmetry group of any member of the families $({^x\Gamma_2})^{3/2}$ or $({^y\Gamma_2})^{3/2}$ is a subgroup of the symmetry group of a $\Gamma_1$ family starting from a vertical Eight in the $yOz$ plane.
Moreover, the symmetry $s$, which if added completes the subgroup to the full symmetry group of $\Gamma_1$, exchanges the elements of the two families corresponding to the same value of the rotation of the frame.
\end{proposition}

\begin{proof}
We need to check that the symmetry group of these members, generated by $rs$ and $\sigma$, is a subgroup of the symmetry group of the $\Gamma_1$ family, generated by $s$ and $\sigma$, with the convention that $\xi_1(0)$ lies at the double point of the, now vertical, Eight (see Figure~\ref{fig:symmetries}).
By Proposition~\ref{choreo} with $\kappa=\frac32$, the $rs$-symmetry for both families $({^x\Gamma_2})^{3/2}$ and $({^y\Gamma_2})^{3/2}$ is the choreography symmetry, which for the $\Gamma_1$ family is realized by $s^2$.
Specifically, let $T=4\pi$ as in Proposition~\ref{choreo}.
The period of $\Gamma_1$ is then $T/2$, so that its generator $s$ in~\eqref{eq:generators} shifts time by $\frac16\cdot\frac{T}{2}=\frac{T}{12}$ and, for a configuration $\xi$ of $\Gamma_1$, we get
\begin{equation*}
s^2\cdot\xi(t)=\Biggl( \xi_2(t-\frac{T}{6}), \xi_3(t-\frac{T}{6}), \xi_1(t-\frac{T}{6})\Biggr),
\end{equation*}
while $\sigma$ is the same for all three families because $\Delta$ keeps being the symmetry with respect to $Ox$.

About the second assertion, let $\xi$ be a configuration of $\Gamma_2$ of period $T=4\pi$, and consider the map
\begin{equation*}
-is:(\xi_1(t),\xi_2(t), \xi_3(t))\mapsto
\Biggl(-i\Sigma\cdot \xi_3(t-\frac{T}{12}),-i\Sigma\cdot \xi_1(t-\frac{T}{12}),-i\Sigma\cdot \xi_2(t-\frac{T}{12})\Biggr)
\end{equation*}
where $s$, hence $\Sigma$, are defined by the action on $\Gamma_1$.
This map sends ${^x\Gamma_2}$ to ${^y\Gamma_2}$, whence its conjugate
\begin{equation*}
s=e^{\frac{3it}{2}}\circ (-is)\circ e^{-\frac{3it}{2}}
\end{equation*}
sends $({^x\Gamma_2})^{3/2}$ to $({^y\Gamma_2})^{3/2}$.
%we look at the following figure:
%\begin{center}
% \includegraphics[scale=0.6]{Figs.pdf}
%
%Figure 2 : The action of $s$ from $^x\Gamma_2$ to $^y\Gamma_2$ during the half-period $T/2$.
%\end{center}
%
%adding the extra rotation of $3\pi$ during the half-period $T/2$ which changes $^x\Gamma_2$ into $(^x\Gamma_2)^{3/2}$ and $^y\Gamma_2$ into $(^y\Gamma_2)^{3/2}$, one gets
%$$s\cdot\eta(t)=\left(C(t)\cdot r_3(t-\frac{T}{12}), C(t)\cdot  r_1(t-\frac{T}{12}), C(t)\cdot  r_2(t-\frac{T}{12})\right),$$
%where, as $T=4\pi$,
%$$C(t)=e^{-\frac{3it}{2}}\Sigma e^{i\frac{\pi}{2}}e^{\frac{3i}{2}(t-\frac{T}{12})}=\Sigma .$$
%
%
%From this formula, {\it where $s$ is the action on the $\Gamma_1=P_{12}$ family for which $\Sigma$ is the symmetry with respect to the plane $xOy$}, one checks easily that $(^y\Gamma_2)^{3/2}$ at $t=0$ is the image by $s$ of $(^x\Gamma_2)^{3/2}$ at $t=0$ and indeed that this relation holds whatever be $t$.
\end{proof}

\begin{figure}[H]
   \centering
   \includegraphics[scale=0.62]{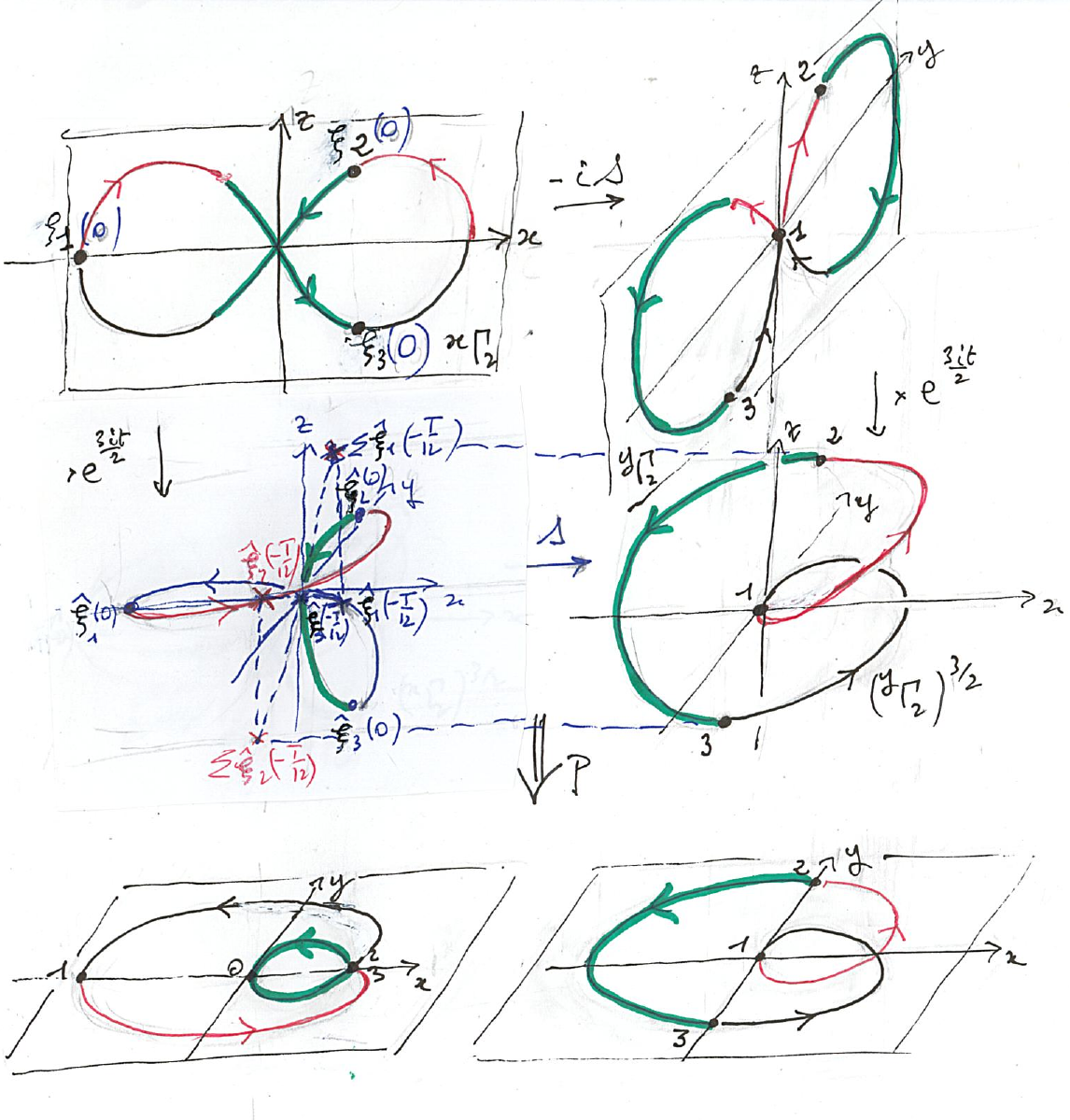}
   \caption{The action of $s$, as acting on $\Gamma_1$, from $({^x\Gamma_2})^{3/2}$ to $({^y\Gamma_2})^{3/2}$ during the half-period $T/2$, where $T=4\pi$ is the period in the $\Gamma_2$ frame.}
  \label{fig:acionofs}
 \end{figure}

The fact that $s$ exchanges the two families, illustrated in Figure~\ref{fig:acionofs}, has the following, a priori surprising, consequence.

\begin{corollary}\label{same}
%while the projections on the plane $xOy$ of the restrictions to $[0,T/2]$ of the two curves supporting $^x\Gamma_2$ and $^y\Gamma_2$ are two different segments,
The projections on the $xOy$ plane of the restrictions to $[0,T/2]$, with $T=4\pi$, of the two curves supporting the respective elements of $({^x\Gamma_2})^{3/2}$ and $({^y\Gamma_2})^{3/2}$ corresponding to any given value of $\Omega$ are the same.
\end{corollary}
\begin{proof} If $p$ denotes the projection on the $xOy$ plane, $p\circ\Sigma=p$, hence if $\xi$ is a choreography belonging to the family
$({^x\Gamma_2})^{3/2}$,
\begin{equation*}
p\circ s\cdot\xi(t)=p\Biggl(\xi_3(t-\frac{T}{12}),\xi_1(t-\frac{T}{12}),\xi_2(t-\frac{T}{12})\Biggr)
\end{equation*}
which belongs to the projection of the same choreography.
\end{proof}
%\begin{center}
% \includegraphics[scale=0.65]{Figrot.pdf}
%
%Figure 3 : The action of $s$ from $(^x\Gamma_2)^{3/2}$ to $(^y\Gamma_2)^{3/2}$ during  half-period $T/2$.
%\end{center}

%more precisely, based on a symetry (same projection of the curve on the xOy plane) between the two families
%$(^x\Gamma2)^{2/3}$ and $(^y\Gamma2)^{2/3}$, existence of the bifurcation
%should be proved without analytical computations by noting that there exists a value of $\Omega$ for which the symetry becomes an auto-symetry of a choreography which must belong to the P12 family.

The existence of $\Omega_{\mathrm{bif}}$ is proved in Section~\ref{sec:numerics} by a computer-assisted continuation of $(\Gamma_2)^{3/2}$ with respect to $\Omega$.
The increase of the symmetry group comes from the fact that $s$, which interchanges the two families, becomes, when they coincide, a symmetry of the common family whose symmetry group becomes the one of the $\Gamma_1$ family.

\begin{theorem}\label{thm:Omega_bif}
The families $({^x\Gamma_2})^{3/2}$ and $({^y\Gamma_2})^{3/2}$ continue from the lazy Eights at $\Omega=3/2$ down to a unique value $\Omega_{\mathrm{bif}}$ near $0.94$ of the rotation of the frame, at which their members coincide.
This value is characterized by an increase of the symmetry group to the one of $\Gamma_1$, the generators $(rs,\sigma)$ (or $(s^2,\sigma)$) being replaced by $(s,\sigma)$; the common member belongs to the $\Gamma_1$ family\footnote{or at least to a completely similar family, as we have no proof of uniqueness}.
\end{theorem}

\begin{figure}[H]
  \centering
  \includegraphics[scale=0.55]{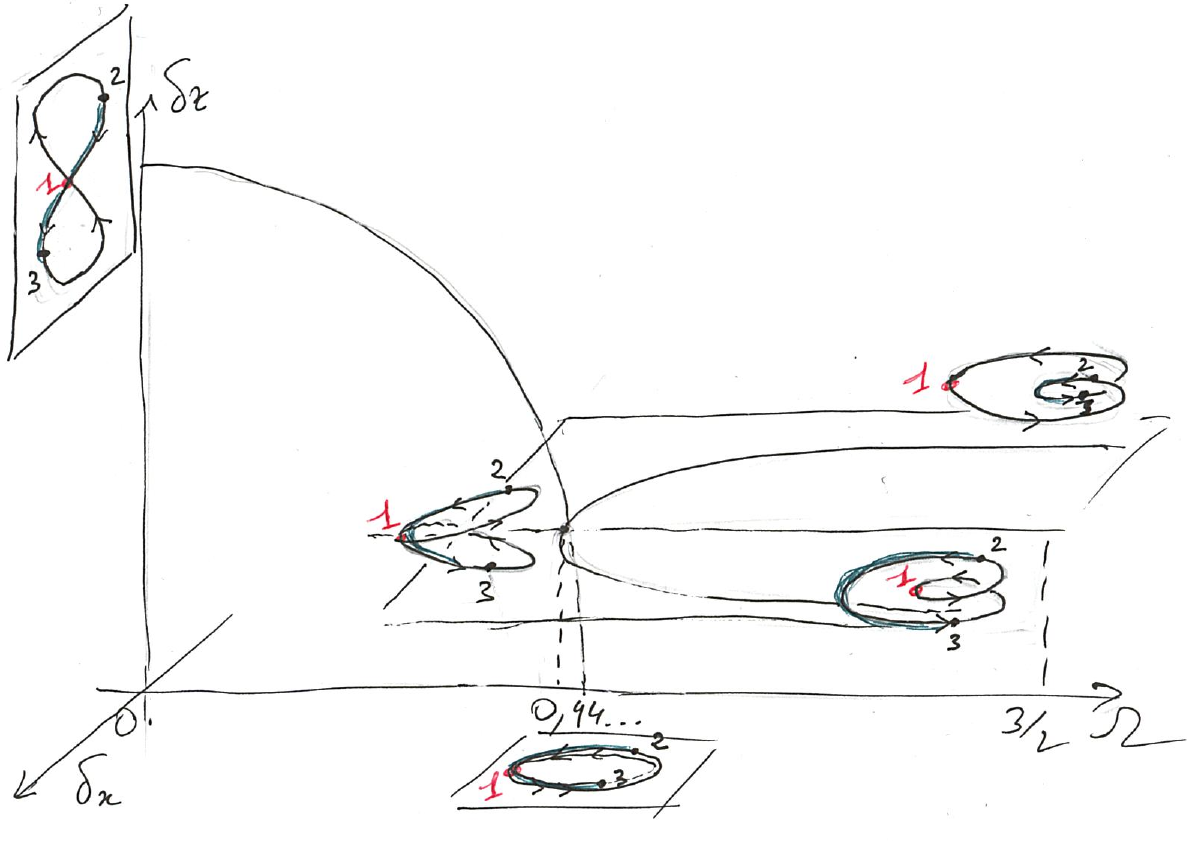}
  \caption{From $({^x\Gamma_2})^{3/2}$ to $({^y\Gamma_2})^{3/2}$.}
  \label{fig:xtoy}
\end{figure}

Topologically, this can be understood as follows.
Looking at the continuous family from $({^x\Gamma_2})^{3/2}$ at $\Omega=3/2$ to $({^y\Gamma_2})^{3/2}$ at $\Omega=3/2$, one concludes that at some point this family meets a choreography completely similar\footnote{i.e.\ with the same topology and symmetries}  to a member of the $\Gamma_1$ family: see Figure~\ref{fig:xtoy} which shows that the small loop and the big loop interchange their locations.
%\footnote{In particular a good parameter for a monotone parametrization of this family is the distance between 1 and the other intersection of the choreography with the $x$ axis. For the original $\Gamma_2$ families it would be the distance between 1 and 1'.}
Moreover, it already follows from Corollary \ref{same} that, at the bifurcation, the projection on the $xOy$ plane of the choreography is a closed curve traversed twice, as are the projections of members of the $\Gamma_1$ family.

\begin{remark}[On the value of $\Omega_{\mathrm{bif}}$]\label{rmk:origin}
As it is not even known whether the Eight is an algebraic or a transcendental curve, it is not likely that the value of $\Omega$ at the meeting with $\Gamma_1$ can be easily characterized conceptually.
Yet an explicit Eight does exist away from the Newtonian potential: it is shown in~\cite{FFO03} that three bodies move choreographically on the lemniscate under a logarithmic potential with a repulsive quadratic term.

In the same spirit, the value of $\Omega_{\mathrm{bif}}$ can be approached by changing the potential to $r \mapsto (r^\lambda - 1)/\lambda$.
Newtonian gravitation corresponds to $\lambda=-1$ and the logarithmic one is $\lambda=0$.
We now explain, in an informal manner, that in the logarithmic case the bifurcation point $B$ is at $L$ itself, where $\Omega=1$, and a perturbative computation near $L$ then gives the expansion of $\Omega_{\mathrm{bif}}$ to first order in $\lambda$.

In the frame of $\Gamma_1$, with period $2\pi$, we write the first body as $\xi_1=(w,z)$, with $z$ along the $Oz$ axis and $w=x+iy$, so that the Lagrange solution $L$, travelled twice per period, is $(a(\lambda) e^{2it}, 0)$ where $a(0)=1$.
For every $\lambda$, the $\Gamma_1$ family leaves $L$ at $\Omega=1$, and locally it consists of $L$ with a small vertical oscillation $z=\eta\sin t+O(\eta^3)$ of amplitude $\eta$, for which
\begin{equation*}
\Omega=1-\frac{\eta^2}{9}+O(\eta^4,\lambda\eta^2).
\end{equation*}
Thus $\eta^2 \approx 9 (1-\Omega)$.
For $\lambda=0$, at $L$ (so $\Omega=1$), the kernel of the linearization of the equations of motion contains the eigenvectors $(e^{it}, 0)$ and $(i e^{it}, 0)$ which break the $\tau$-symmetry.
We restrict our attention to $(e^{it}, 0)$ which is the only one of the two that is $\sigma$-symmetric.
For small $\lambda<0$, along $\Gamma_1$, as $\Omega$ decreases from $1$, the associated eigenvalue reads
\begin{equation*}
\mu(\Omega,\lambda) \approx \frac{\lambda}{2}+10\,(1-\Omega).
\end{equation*}
Hence, since $B$ occurs at $\mu(\Omega,\lambda)=0$, we obtain
\begin{equation*}
\Omega_{\mathrm{bif}}(\lambda) \approx 1+\frac{\lambda}{20},
\end{equation*}
which gives about $0.95$ for Newtonian gravitation $\lambda=-1$.
\end{remark}

\begin{figure}[H]
  \centering
  \includegraphics[scale=0.55]{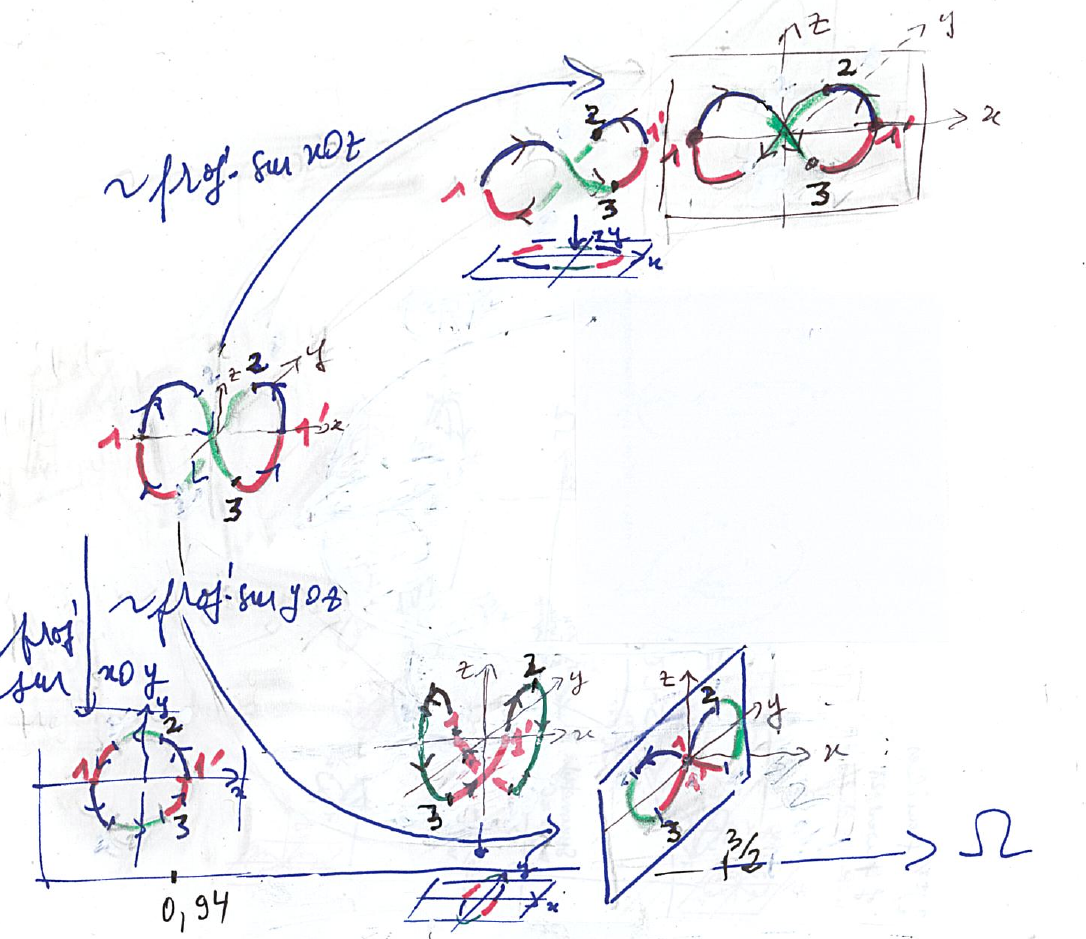}
  \caption{From ${^x\Gamma_2}$ to ${^y\Gamma_2}$.}
  \label{fig:ytox}
\end{figure}

\section{The action (speculative)}\label{sec:action}

Recalling that the velocity part of the action in the rotating frame is computed using the velocity in the inertial frame and looking at Figure~2 in~\cite{ABT}, the action in the space of $2\pi$-periodic loops satisfying the $({^x\Gamma_2})^{3/2}$ = $({^y\Gamma_2})^{3/2}$ symmetry (choreography and $\sigma$ where $\Delta$ is the symmetry with respect to $Ox$) could behave as in the following figure:

\begin{figure}[H]
  \centering
  \includegraphics[scale=0.75]{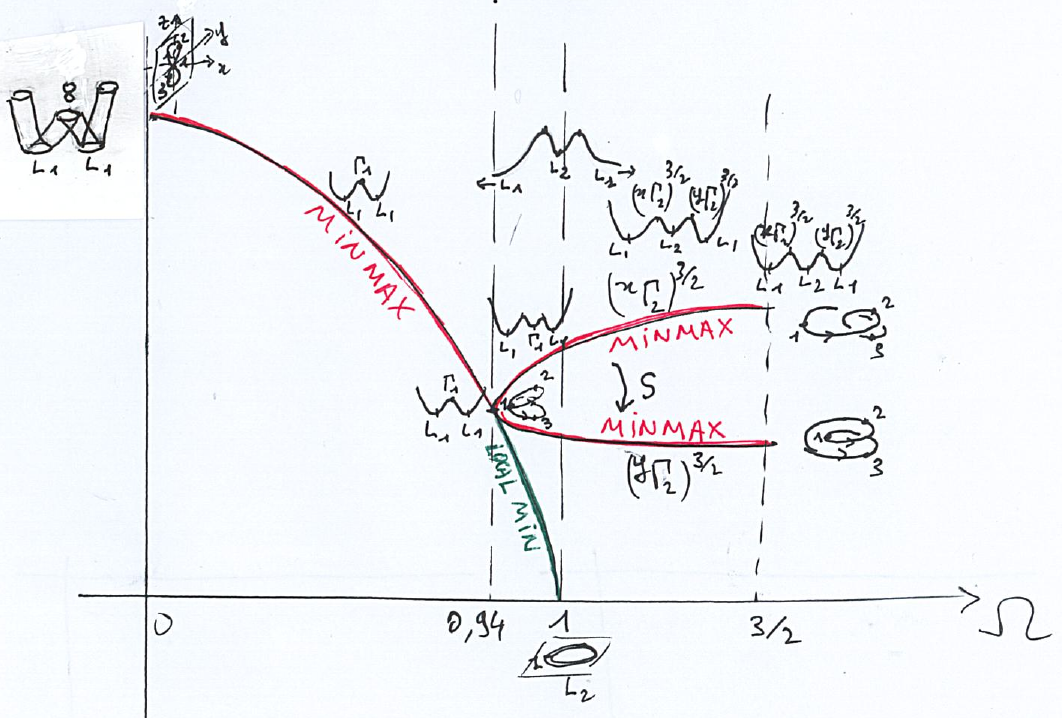}
  \caption{The action of the 3 families for the $({^x\Gamma_2})^{3/2}$ = $({^y\Gamma_2})^{3/2}$-symmetry.}
  \label{fig:action}
\end{figure}

Indeed, note that a priori, the bifurcation point at $\Omega=\Omega_{\mathrm{bif}}$ is, as all the elements of the $\Gamma_1$ family, a generic minimum of the action on the space of $\Gamma_1$-symmetric loops of period $2\pi$.
But, considered as an element of the larger space of $(\Gamma_2)^{3/2}$-symmetric loops of period $2\pi$, it is a degenerate minimum which bifurcates to a minimax.

The two $L_1$ in the representation of the partial graphs of the action are image one of the other by $\tau$ defined in  (\ref{def tau}) except when $\Omega=0$ where whole circles of $L_1$ and Eight solutions with the required symmetry are produced by rotating their respective planes around the $x$ axis.

%Let us replace the spaces of $(\Gamma_2)^{3/2}$-symmetric (resp. $\Gamma_1$-symmetric) loops of period $2\pi$ by a plane $\R^2$ with coordinates $x,y$ (resp. the subspace $x=0$).
%Then, a simple model for the action of the families $({^x\Gamma_2})^{3/2}$ and $({^y\Gamma_2})^{3/2}$ becomes the function $A(x,y)=x^4+(\Omega-\Omega_{\mathrm{bif}})x^2+y^2$.

\pagebreak

\section{The global families}\label{sec:global}

We exhibit finally a global continuation of $\Gamma_2$ into a compact family parame\-trized by the circle, the velocity of rotation of the frame along the family being continuous but not monotone and vanishing four times.
Our choice of coordinates is such that these four values of the parameter correspond to the Eights of the two ``lazy'' types, respectively  in the $xOz$ and $yOz$ planes and their images under the symmetries with respect to the two vertical planes of coordinates $xOz$ and $yOz$.

\begin{figure}[H]
  \centering
  \includegraphics[scale=0.6]{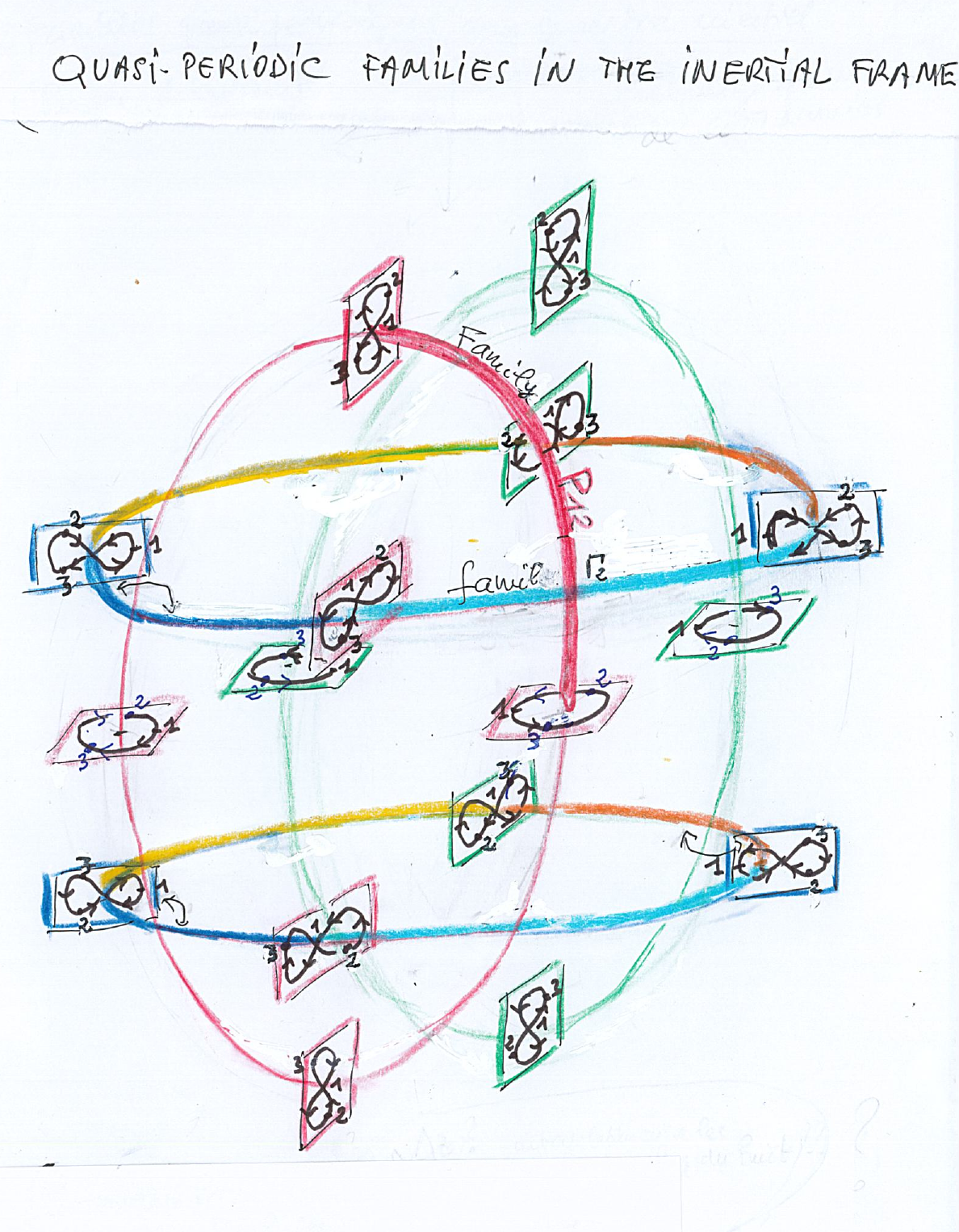}
  \caption{The complete $\Gamma_1$ and $\Gamma_2$ families (inertial frame).}
  \label{fig:Inertialframe}
\end{figure}

The three figures which follow depict the global families $\Gamma_1$ and $\Gamma_2$ in different frames:

{\bf 1)} In Figure~\ref{fig:Inertialframe} (inertial frame) we have families of quasi-periodic solutions, lying on tori, which join different types of Eights.

\begin{figure}[H]
  \centering
  \includegraphics[scale=0.57]{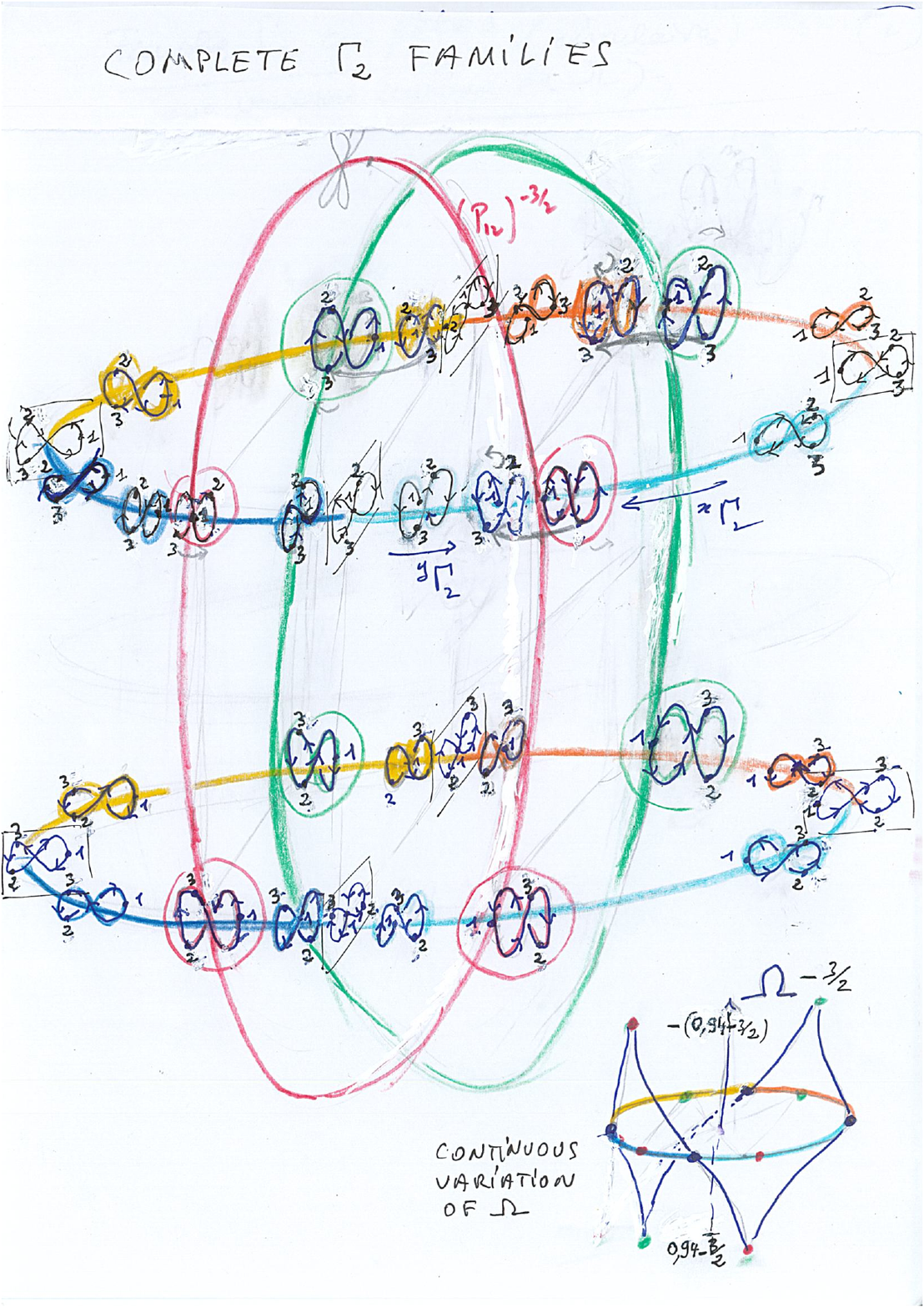}
  \caption{The complete $\Gamma_1$ and $\Gamma_2$ families ($\Gamma_2$ frame).
Bottom right: the rotation $\Omega-\frac32$ of the $\Gamma_2$ frame along the family, which vanishes at the four Eights.}
  \label{fig:Gamma2frame}
\end{figure}

{\bf 2)} In Figure~\ref{fig:Gamma2frame} ($\Gamma_2$ frames) two global $\Gamma_2$ families of choreographies are depicted.

\begin{figure}[H]
  \centering
  \includegraphics[scale=0.58]{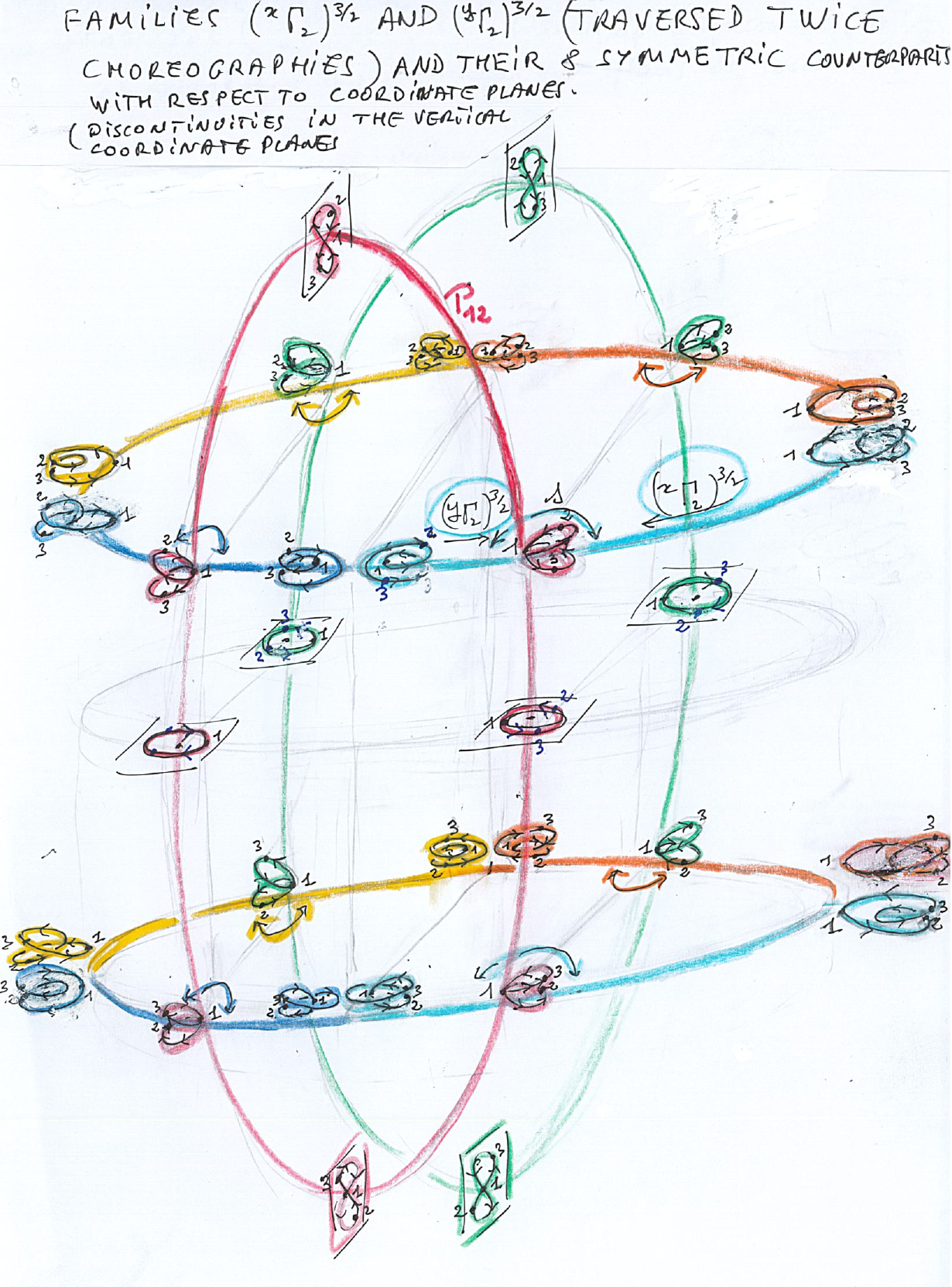}
  \caption{The complete $\Gamma_1$ and $\Gamma_2$ families ($\Gamma_1$ frame).}
  \label{fig:Gamma1frame}
\end{figure}

{\bf 3)} In Figure~\ref{fig:Gamma1frame} ($\Gamma_1$ frames) addition of one turn and a half per half-period necessarily implies discontinuities in the rotation of the frames.

%\begin{center}
% \includegraphics[scale=0.7]{fig2bis}
%\end{center}

\begin{remark}[Topology of the $\Gamma_2$ family]
  \label{rmk:topology}
  Suppose the rotation axis $Oz$ (with its orientation) and the period are fixed.
  Two objects are natural: the union of the closed curves defined by the $\Gamma_2$-invariant loops in the $\Gamma_2$ rotating frame and its saturation by the rotations about $Oz$.
  Using that each solution of the $\Gamma_2$ family, seen as a curve in the phase space, has no double point, and that, as Figure~\ref{fig:Gamma2frame} shows, the $\Gamma_2$ family is a trivial $S^1$-bundle over $S^1$, the first set consists in two copies of the $2$-torus (corresponding to the two horizontal blue half-circles on the figure), while the saturated family consists in two copies of the $3$-torus.
\end{remark}

In contrast, we claim the following.

\begin{remark}[Topology of the $\Gamma_1$ family]
The analogues for the $\Gamma_1$ family are respectively the Klein bottle and, in the saturated case, the lens space $L(4,1)$ (as mentioned in \cite{CF-CRAS}).
Indeed, consider first the family of $\Gamma_1$-symmetric loops, each of them being seen in its own rotating frame; the $\Gamma_1$-symmetry fixes the representative of each relative periodic orbit modulo rotations about $Oz$.
The family starts with a Lagrange solution $L_+$, passes through the Eight and ends with another Lagrange solution $L_-$, distinct from $L_+$ (the two triangles rotate in opposite directions).
The interior of this family, obtained by removing $L_\pm$, is a cylinder $(-1,1)\times\R/2\pi\Z$.
Indeed, written in inertial variables, i.e.\ with velocity $\dot\xi-\Omega\,e_z\times\xi$, the loop of each member lies on its invariant torus, and the tori of distinct motions are disjoint; we assume, as the numerics indicate, that distinct members are distinct motions, even up to rotations about $Oz$ and time translations.
In the frame of the $\Gamma_1$ family, which rotates once per period in the retrograde direction, each Lagrange solution is described twice per period.
Hence each boundary circle of the cylinder must be quotiented individually by the antipodal map $t\sim t+\pi$.
Each half of the $\Gamma_1$ family is thus a cylinder one boundary circle of which is quotiented by the antipodal map, i.e.\ a M\"obius strip, whose core circle is a Lagrange solution.
These two strips are glued along their common boundary circle, which is the Eight.
The result is a compact surface, which is non-orientable since it contains a M\"obius strip, and whose Euler characteristic equals $0$, as for the annulus (the quotients replace circles by circles).
So it must be a Klein bottle.

Let us now saturate this family by the rotations about $Oz$, to get a family $\mathcal G_1$ of invariant tori.
Deprived of the two Lagrange circles $C_\pm=SO(2)\cdot L_\pm$, $\mathcal G_1$ is a thickened torus $\T^2\times(-1,1)$, whose tori $\mathcal T_s=\T^2\times\{s\}$ are the $SO(2)$-orbits of the members of the family.
On each $\mathcal T_s$, let $(\gamma,\beta)$ be the basis of $H_1(\mathcal T_s;\Z)$ such that $\gamma$ is the homology class of the choreography, and $\beta$ the homology class of a full orbit of $SO(2)$; since the interval is contractible, these bases are transported continuously along the family.
In the neighborhood of $C_\pm$, the union of the $\mathcal T_s$'s and of $C_\pm$ is a solid torus $V_\pm$, whose core circle is the Lagrange solution.
So $\mathcal G_1$ is the union of two solid tori, glued along a torus, which can be taken to be the $SO(2)$-orbit $\mathcal T_0$ of the $\Gamma_1$-symmetric Eight (or of any other member of the family).

Let us describe the gluing explicitly.
Cut $\mathcal G_1$ along $\mathcal T_0$, and let $V_\pm$ be the union of $C_\pm$ and of the tori $\mathcal T_s$, $\pm s\geq 0$.
These are two solid tori with the same boundary $\mathcal T_0$, and their meridians, transported to $\mathcal T_0$ through the thickened torus, are $\mu_\pm=\gamma\mp 2\beta$.
In the basis $(\gamma,\beta)$ of $H_1(\mathcal T_0;\Z)$, both $(\mu_+,\beta)$ and $(\mu_-,\beta)$ are bases, with matrices $\begin{pmatrix}1&0\\ \mp2&1\end{pmatrix}$ of determinant $1$.

Let $D^2\times S^1$ be the standard solid torus, with meridian $m=\partial D^2\times\{1\}$ and longitude $\ell=\{1\}\times S^1$.
Since $(\mu_\pm,\beta)$ is a basis, there is a homeomorphism $\mathcal T_0\to\partial(D^2\times S^1)$ sending $\mu_\pm$ to $m$ and $\beta$ to $\ell$, unique up to isotopy.
As it sends meridian to meridian, it extends to a homeomorphism $\psi_\pm:V_\pm\to D^2\times S^1$.
Hence
\begin{equation*}
\mathcal G_1\simeq (D^2\times S^1)\cup_\varphi(D^2\times S^1),\qquad \varphi=\psi_+\circ\psi_-^{-1}\big|_{\partial(D^2\times S^1)},
\end{equation*}
and, since $\mu_-=\mu_++4\beta$, the gluing map acts on $H_1$ by
\begin{equation*}
\varphi_*(m)=\psi_{+*}(\mu_-)=m+4\ell,\qquad \varphi_*(\ell)=\ell, \qquad\text{i.e.}\qquad \varphi_*=\begin{pmatrix}1&0\\4&1\end{pmatrix}
\end{equation*}
in the basis $(m,\ell)$.
A homeomorphism of the torus is determined up to isotopy by its action on $H_1$, and the glued manifold only depends on the isotopy class of $\varphi$.
Gluing two solid tori by a map with $\varphi_*(m)=q\,m+p\,\ell$ yields the lens space $L(p,q)$; here $p=4$ and $q=1$, so that $\mathcal G_1\simeq L(4,1)$.
\end{remark}

%!TEX root = Rotating Eights II.tex

\section{Proof of the existence of $(\Gamma_2)^{3/2}$}\label{sec:numerics}

We now recast Proposition~\ref{prop:symmetry_rotGamma2}, which relates the symmetries of $\Gamma_1$, $\Gamma_2$ and $(\Gamma_2)^{3/2}$, in a functional analytic setting, where the existence of $(\Gamma_2)^{3/2}$ becomes a zero-finding problem.
Recall that $\rho = (\rho_1, \rho_2, \rho_3)$ denotes the motion of the three bodies in the inertial frame which satisfies the equations of motion
\begin{equation}
\ddot \rho_j = - \sum_{k \neq j} \frac{\rho_j - \rho_k}{\|\rho_j - \rho_k\|^3}, \qquad j = 1, 2, 3.
\end{equation}
In the rotating frame, the position of each of the three bodies is given by
\begin{equation}
\xi_j (t, \Omega) = e^{i \Omega t} \rho_j (t), \qquad j=1, 2, 3.
\end{equation}
We write everything in terms of the first body $U = \xi_1$, so that the whole choreography is recovered through the time shift
\begin{equation}
\xi_{j+1} (t) = [\mathcal{S}^{j} U](t) = U\left(t + \frac{2\pi}{3}j\right), \qquad U = \xi_1.
\end{equation}
This amounts to quotienting out the temporal choreography symmetry.
Indeed, the symmetry group of $\Gamma_1$ is isomorphic to $D_6(s, \sigma)$, of order $12$, and the choreographic symmetry $s^2$ generates a normal subgroup $\Z_3(s^2)$ of order $3$; encoding it in the reduction $\xi_{j+1} = \mathcal{S}^j U$ leaves the quotient $D_6(s, \sigma) / \Z_3(s^2) \cong \Z_2(\tau) \times \Z_2(\sigma)$, of order $4$, to act on the single body $U$.
We make a slight abuse of notation by denoting with the same symbol $\sigma$ the group element acting on $\xi$ and on a single body $U$.

The expression of $\tau$ follows from the action of $s$ on a configuration $\xi = (\xi_1, \xi_2, \xi_3)$ of $\Gamma_1$, as described in~\eqref{eq:generators} with $T=2\pi$.
Since $\xi_1(t) = \Sigma \xi_3(t - \frac{\pi}{3})$ and $\xi_3 = \mathcal{S}^2 U$,
\begin{equation}
\xi_1 (t)
= \Sigma \xi_3 (t - \frac{\pi}{3})
= \Sigma [\mathcal{S}^2 U] (t - \frac{\pi}{3})
= \Sigma U\left(t - \frac{\pi}{3} + \frac{2\pi}{3} \cdot 2\right)
= \Sigma U(t + \pi).
\end{equation}
To sum up, the incarnation of the generators of the symmetry group $D_6(s, \sigma)$ of $\Gamma_1$, acting on the single body $U$, takes the form
\begin{equation}\label{def tau}
\begin{cases}
\tau \cdot U(t) = \Sigma U(t+\pi), \\
\sigma \cdot U(t) = \Delta U(-t),
\end{cases}
\end{equation}
where $\Sigma$ is the symmetry with respect to the $xOy$ plane and $\Delta$ is the symmetry with respect to the $Ox$ line (see Figure~\ref{fig:symmetries}), that is,
\begin{equation}
\Sigma = \begin{pmatrix} 1 & & \\ & 1 & \\ & & -1 \end{pmatrix}, \qquad
\Delta = \begin{pmatrix} 1 & & \\ & -1 & \\ & & -1 \end{pmatrix}.
\end{equation}

With this reduction, a relative choreography is obtained by solving the system, for $U = U(t, \Omega)$,
\begin{equation}\label{eq:nbody_rot}
0
= G(U, \Omega)
= \partial_t^2 U - 2\Omega \bar{J} \partial_t U - \Omega^2 \bar{I} U + f(U), \qquad
f(U) = \sum_{j = 1}^{2} \frac{U - \mathcal{S}^j U}{\|U - \mathcal{S}^j U\|^3},
\end{equation}
where
\begin{equation}
\bar{J} = \begin{pmatrix}  & -1 & \\ 1 & & \\ & & 0 \end{pmatrix}, \qquad
\bar{I} = \begin{pmatrix}  1 & & \\ & 1 & \\ & & 0 \end{pmatrix}.
\end{equation}

By Proposition~\ref{prop:symmetry_rotGamma2}, for each value of $\Omega$, the members of $({^x\Gamma_2})^{3/2}$ and $({^y\Gamma_2})^{3/2}$ are, in terms of the first body, two $\sigma$-invariant zeros ${^xU}$ and ${^yU}$ of $G(\,\cdot\,, \Omega)$ exchanged by $\tau$, that is, ${^yU} = \tau \cdot {^xU}$.
We therefore work in the space $\mathscr{X}$ of $2\pi$-periodic functions $U$ such that $\sigma \cdot U = U$.
Hence $\mathscr{X} = \mathscr{X}^{+} \oplus \mathscr{X}^{-}$, where $\mathscr{X}^{\pm} = \left\{ U \in \mathscr{X}, \ \tau \cdot U = \pm U \right\}$ and $\mathscr{X}^{+}$ consists of the loops having the full symmetry of $\Gamma_1$.
So ${^xU}$ and ${^yU}$ have the same component $U^+$ in $\mathscr{X}^{+}$ and opposite components in $\mathscr{X}^{-}$:
\begin{equation*}
{^xU} = U^+ + u, \qquad {^yU} = U^+ - u, \qquad U^+ \in \mathscr{X}^{+}, \quad u \in \mathscr{X}^{-}.
\end{equation*}

At the bifurcation, ${^xU}$ and ${^yU}$ merge into a degenerate zero of $G$, so that neither family can be continued through it on its own.
We therefore track the two families together as the pair $\{{^xU}, {^yU}\}$.
This amounts to working in the quotient $\mathscr{X} / \tau \cong \mathscr{X}^{+} \times (\mathscr{X}^{-} / \{\pm 1\})$, in which the two families form a single curve.

An element of $\mathscr{X}^{-} / \{\pm 1\}$ is a vector $u$ up to the sign change $u \mapsto -u$.
We fix a functional $\ell \in (\mathscr{X}^{-})^*$ and set $a = \ell(u)$, assumed nonzero for now.
The normalized vector
\begin{equation}\label{eq:re8-normalization}
U^- = \frac{u}{a}, \qquad \text{so that } \ell(U^-) = 1,
\end{equation}
is unchanged by $u \mapsto -u$.
Since $a \in \R$ picks up the sign, only its class in $\R / \{\pm 1\}$ matters, that is, $\varepsilon = a^2$ (so that $\pm u = \pm\sqrt{\varepsilon}\,U^-$).
Then the pair $\{{^xU}, {^yU}\}$ is represented by $(U^+, U^-, \varepsilon)$.

The equation splits in the same way.
Since $G(\,\cdot\,, \Omega)$ is equivariant under $\tau$, we have $\tau \cdot G(U^+ + a U^-, \Omega) = G(U^+ - a U^-, \Omega)$, so that the component of $G(U^+ + a U^-, \Omega)$ in $\mathscr{X}^{+}$ is even in $a$ and its component in $\mathscr{X}^{-}$ is odd in $a$:
\begin{equation}\label{eq:parity_split}
\begin{aligned}
G(U^+ + a U^-, \Omega) &= G^+ + a G^-, \\
G^+ &= \frac{G(U^+ + a U^-, \Omega) + G(U^+ - a U^-, \Omega)}{2} \in \mathscr{X}^{+}, \\
G^- &= \frac{G(U^+ + a U^-, \Omega) - G(U^+ - a U^-, \Omega)}{2a} \in \mathscr{X}^{-},
\end{aligned}
\end{equation}
where $G^\pm = G^\pm(U^+, U^-, \varepsilon, \Omega)$ are both even in $a$, hence functions of $\varepsilon$.
For $a \neq 0$, $G(U^+ + a U^-, \Omega) = 0$ if and only if $G^+ = 0$ and $G^- = 0$.
This system remains meaningful at $a = 0$, where
\begin{equation}\label{eq:re8-at-zero}
G^+ \big|_{\varepsilon = 0} = G(U^+, \Omega), \qquad
G^- \big|_{\varepsilon = 0} = D_U G(U^+, \Omega) U^- .
\end{equation}
Hence the system $G^+ = 0$, $G^- = 0$, together with the normalization~\eqref{eq:re8-normalization}, encodes the two relative choreographies $U^+ \pm \sqrt{\varepsilon}\, U^-$, exchanged by $\tau$, when $\varepsilon > 0$, and a $\tau$-symmetric relative choreography $U^+$ with a normalized kernel vector $U^- \in \mathscr{X}^{-}$ when $\varepsilon = 0$.
In particular, a member $U^+$ of $\Gamma_1$ gives a zero of this system only if $D_U G(U^+, \Omega)$ has a kernel vector in $\mathscr{X}^{-}$, that is, only at the point where $(\Gamma_2)^{3/2}$ meets $\Gamma_1$.

% \begin{remark}[Pitchfork bifurcation]\label{rmk:re8-coordinates}
% In more analytical terms, the idea behind this construction is that of a pitchfork bifurcation: $\Gamma_1$ is the trivial branch, and $(\Gamma_2)^{3/2}$ bifurcates from it in the direction of a kernel vector lying in $\mathscr{X}^{-}$, the symmetry $\tau$ exchanging its two sides.
% Accordingly, $\Omega \mapsto a(\Omega)$ has a square-root singularity at the bifurcation, whereas $\varepsilon = a^2$ is smooth with a simple zero, which makes $\varepsilon$ the right unknown for a continuation in $\Omega$.
% \end{remark}

To make $G^\pm$ explicit, with only finitely many derivatives to handle, we first write $G$ as a polynomial following~\cite{H-poly}.
Introduce $V = \partial_t U$, $w = 1 / \|U - \mathcal{S} U\|$ and the time-reversal operator $[\mathcal{R} u](t) = u(-t)$.
Since $U$ is $\sigma$-symmetric, we have that $1 / \|U - \mathcal{S}^2 U\| = \mathcal{R} w$.
Then, $G(U, \Omega) = 0$ becomes $\hat G(U, V, w, \alpha; \Omega) = 0$ with
\begin{equation}\label{eq:re8-poly}
\hat G
= \begin{pmatrix}
\partial_t V - \Omega^2 \bar{I} U - 2\Omega \bar{J} V + w^3 (U - \mathcal{S} U) + (\mathcal{R} w)^3 (U - \mathcal{S}^2 U) \\
\partial_t U - V \\
\partial_t w + \alpha + w^3 \langle U - \mathcal{S} U, V - \mathcal{S} V \rangle
\end{pmatrix},
\end{equation}
where the last row is the differential equation satisfied by $w$.
This equation only determines $w^{-2} - \|U - \mathcal{S} U\|^2$ up to a constant, so we subject it to the initial condition
\begin{equation}\label{eq:re8-ic}
0 = \gamma(U, w) = \big[ w^2 \|U - \mathcal{S} U\|^2 \big](0) - 1 .
\end{equation}
The unfolding parameter $\alpha \in \R$ balances this additional equation, and will be proven to vanish whenever $\hat G = 0$ admits a periodic solution.
The map $\hat G$ is again equivariant under $\tau$, acting on $V$ as on $U$ and on $w$ by the half-period shift, since $\tau$ commutes with $\mathcal{R}$, $\mathcal{S}$ and with pointwise products.

The argument leading to the decomposition~\eqref{eq:parity_split} applies to $\hat G$ as well.
Writing
\begin{equation}
U = U^+ + a U^-, \qquad V = V^+ + a V^-, \qquad w = w^e + a w^o,
\end{equation}
with $V^\pm \in \mathscr{X}^{\pm}$, $w^e \in \mathscr{X}^{e}$ and $w^o \in \mathscr{X}^{o}$, where $\mathscr{X}^{e}$ and $\mathscr{X}^{o}$ denote the spaces of scalar periodic functions $w$ such that $w(t+\pi) = w(t)$ and $w(t+\pi) = -w(t)$ respectively, we get
\begin{equation}\label{eq:re8-poly-split}
\hat G(U^+ + a U^-, V^+ + a V^-, w^e + a w^o, \alpha; \Omega) = \hat G^+ + a \hat G^- .
\end{equation}
Here $\hat G^\pm$ are polynomials in $(U^\pm, V^\pm, w^e, w^o, \varepsilon)$, obtained by expanding the products and collecting the even and odd powers of $a$; for instance,
\begin{equation*}
(w^e + a w^o)^3 = \big[ (w^e)^3 + 3 \varepsilon w^e (w^o)^2 \big] + a \big[ 3 (w^e)^2 w^o + \varepsilon (w^o)^3 \big].
\end{equation*}
Additionally, the initial condition~\eqref{eq:re8-ic} involves $a = \sqrt{\varepsilon}$ and not only $\varepsilon$.
As for $\hat G$, we split it into its even and odd parts in $a$,
\begin{equation}\label{eq:re8-gamma}
\gamma(U^+ + a U^-, w^e + a w^o) = \gamma^+ + a \gamma^-,
\end{equation}
where $\gamma^\pm$ are real numbers depending on $a$ only through $\varepsilon$.
It turns out that imposing $\gamma^+ = 0$ suffices.
This is the initial condition when $a = 0$ and, in general, it fixes the constant of integration, after which $\gamma^- = 0$ holds automatically (see the proof of Proposition~\ref{prop:re8-zeros}).

Combining everything together, we finally arrive at the zero-finding problem
\begin{equation}\label{eq:re8-system}
0 = F(U^+, U^-, V^+, V^-, w^e, w^o, \varepsilon, \alpha; \Omega)
= \begin{pmatrix}
\hat G^+ \\
\hat G^- \\
\ell(U^-) - 1 \\
\gamma^+
\end{pmatrix}.
\end{equation}

\begin{proposition}\label{prop:re8-zeros}
For some $\Omega$, let $(U^+, U^-, V^+, V^-, w^e, w^o, \varepsilon, \alpha)$ be a zero of $F$ such that $\varepsilon \ge 0$.
Then $\alpha = 0$, and $U^+ + \sqrt{\varepsilon} U^-$ and $U^+ - \sqrt{\varepsilon} U^-$ are two zeros of $G(\,\cdot\,, \Omega)$, images of one another by $\tau$.
If moreover $\varepsilon = 0$, then $U^+ \in \mathscr{X}^{+}$ is a zero of $G(\,\cdot\,, \Omega)$ and $U^- \in \mathscr{X}^{-}$ is a non-zero element of $\ker D_U G(U^+, \Omega)$.
\end{proposition}

\begin{proof}
Let $a = \sqrt{\varepsilon}$ and $(U_\pm, V_\pm, w_\pm) = (U^+ \pm a U^-, V^+ \pm a V^-, w^e \pm a w^o)$.
By~\eqref{eq:re8-poly-split}, $\hat G(U_\pm, V_\pm, w_\pm, \alpha; \Omega) = \hat G^+ \pm a \hat G^- = 0$.
First, $w_\pm$ does not vanish.
Indeed, if $\alpha = 0$, a zero of $w_\pm$ forces $w_\pm = 0$ by uniqueness for the last row of~\eqref{eq:re8-poly} which contradicts $\gamma^+ = 0$; if $\alpha \neq 0$, then $\partial_t w_\pm = -\alpha$ at every zero of $w_\pm$, so that $w_\pm$ always crosses zero in the same direction, which contradicts its periodicity.
Therefore, the last row of~\eqref{eq:re8-poly} gives
\begin{equation*}
\partial_t \left( w_\pm^{-2} - \|U_\pm - \mathcal{S} U_\pm\|^2 \right) = 2 \alpha w_\pm^{-3} .
\end{equation*}
The left-hand side has zero average over a period and $w_\pm^{-3}$ has a constant sign, whence $\alpha = 0$.
So $w_\pm^{-2} - \|U_\pm - \mathcal{S} U_\pm\|^2$ is a constant $c_\pm$; both constants are equal since
\begin{align*}
c_- = \bigl(w_-(t)\bigr)^{-2} - \|[U_- - \mathcal{S} U_-](t)\|^2
&= \bigl(w_+(t+\pi)\bigr)^{-2} - \|[\tau \cdot (U_+ - \mathcal{S} U_+)](t)\|^2 \\
&= \bigl(w_+(t+\pi)\bigr)^{-2} - \|[U_+ - \mathcal{S} U_+](t+\pi)\|^2 \\
&= c_+.
\end{align*}
Writing $c = c_+ = c_-$, we have by construction $\gamma(U_\pm, w_\pm) = - c\, w_\pm(0)^2$ and, taking the even part in $a$, we get
\begin{equation}
\gamma^+ = - c \left( w^e(0)^2 + \varepsilon w^o(0)^2 \right),
\end{equation}
where the factor of $c$ is positive since $w_\pm$ does not vanish.
Hence $\gamma^+ = 0$ forces $c = 0$, that is, $w_\pm^2 = 1 / \|U_\pm - \mathcal{S} U_\pm\|^2$.
If $w_\pm$ were negative, the first row of~\eqref{eq:re8-poly} would be the three-body problem with repulsive forces, for which the moment of inertia $I = \sum_{j=0}^{2} \|\mathcal{S}^j U_\pm\|^2$ satisfies $\partial_t^2 I > 0$ by the Lagrange--Jacobi identity, which contradicts the periodicity of $U_\pm$.
Hence $w_\pm = 1 / \|U_\pm - \mathcal{S} U_\pm\|$ and $G(U_\pm, \Omega) = 0$.
At $\varepsilon = 0$, the identity~\eqref{eq:re8-at-zero} applied to $\hat G$ gives $D_U G(U^+, \Omega) U^- = 0$, and $U^- \neq 0$ since $\ell(U^-) = 1$.
\end{proof}

\subsection*{Computer-assisted proof of the branch and the bifurcation}

We are now ready to prove Theorem~\ref{thm:Omega_bif}.
Following a branch of zeros of $F$ with respect to $\Omega$, from a point where $\varepsilon$ vanishes to the lazy Eights at $\Omega = 3/2$, yields both the bifurcation from $\Gamma_1$ and the whole branch emanating from it.

\begin{proof}[Proof of Theorem~\ref{thm:Omega_bif}]
The proof consists in verifying the local contraction of a quasi-Newton operator near a numerical approximation of the branch, expanded in Chebyshev series with respect to $\Omega$ as in~\cite{BH} and in Fourier (with the prescribed symmetries) with respect to $t$.
The functional analytic setup is similar to~\cite[Section~3]{CG-AHLM-J}.

Let $\chi = (U^+, U^-, V^+, V^-, w^e, w^o, \varepsilon, \alpha)$, seen as a function of $\Omega \in [\Omega_{\min}, 3/2]$, and write $\mathcal{F}$ for the map acting on the whole branch, namely $[\mathcal{F}(\chi)](\Omega) = F(\chi(\Omega); \Omega)$.

Let $\nu_t, \nu_\Omega > 1$.
Given a function $\phi$ of $(t, \Omega)$, $2\pi$-periodic in $t$, we denote by $\phi_{n,k}$ its Fourier--Chebyshev coefficients, that is,
\begin{equation}
\phi(t, \Omega) = \sum_{k \in \Z} \Bigl( \phi_{0,k} + 2 \sum_{n \ge 1} \phi_{n,k} T_n(\theta) \Bigr) e^{ikt},
\qquad \theta = \frac{2\Omega - \Omega_{\min} - \tfrac32}{\tfrac32 - \Omega_{\min}} \in [-1, 1],
\end{equation}
and we consider the norm
\begin{equation}\label{eq:re8-ell1}
\| \phi \| = \sum_{k \in \Z} \Bigl( |\phi_{0,k}| + 2 \sum_{n \ge 1} |\phi_{n,k}| \, \nu_\Omega^n \Bigr) \nu_t^{|k|} .
\end{equation}
Here, $T_n$ represents the $n$-th Chebyshev polynomial of the first kind.
The scalar components $\varepsilon$ and $\alpha$ are treated likewise, with Chebyshev series only, and $\| \chi \|$ is the sum of the norms of the components of $\chi$.
We denote by $\mathcal{X}$ the Banach space of all such $\chi$ with $\| \chi \| < \infty$.
Define the truncation operators $\Pi_K$ and $\Pi_{N,K}$ by
\begin{equation}
(\Pi_K \phi)_{n,k} =
\begin{cases}
\phi_{n,k}, & |k| \le K, \\
0, & |k| > K,
\end{cases}
\qquad
(\Pi_{N,K} \phi)_{n,k} =
\begin{cases}
\phi_{n,k}, & n \le N, \ |k| \le K, \\
0, & \text{otherwise},
\end{cases}
\end{equation}
acting component-wise on $\chi$.
Fixing $N, K > 0$, we construct an interpolation $\bar{\chi} = \Pi_{N,K} \bar{\chi}$ of the zeros of $F$ at the Chebyshev nodes of $[\Omega_{\min}, 3/2]$.
In particular, the numerical branch passes precisely through $\Omega = 3/2$.

The functional $\ell$ from~\eqref{eq:re8-system} must now be chosen.
Given a numerical approximation $\zeta = \Pi_K \zeta \in \mathscr{X}^{-}$ of the kernel vector of $D_U G$ at the bifurcation, we set $\ell = \langle \zeta, \cdot\, \rangle / \langle \zeta, \zeta \rangle$, where, for $\phi = (\phi_x, \phi_y, \phi_z)$,
\begin{equation}
\langle \zeta, \phi \rangle = \sum_{|k| \le K} (\zeta_x)_k^* \, (\phi_x)_k + (\zeta_y)_k^* \, (\phi_y)_k + (\zeta_z)_k^* \, (\phi_z)_k ,
\end{equation}
where the $k$-th subscript denotes the Fourier coefficient and the superscript ${}^*$ the complex conjugation.
The normalization $\ell(U^-) = 1$ then reads $\langle \zeta, U^-(\Omega) - \zeta \rangle = 0$.
For convenience, the normalization condition is constructed so that $\ell = \ell \, \Pi_K$, that is, it only involves finitely many Fourier coefficients.

The map $\mathcal{F}$ and the Banach space $\mathcal{X}$ being now described, we prove the existence of a zero near $\bar{\chi}$ by considering the fixed-point operator
\begin{equation}
\mathcal{T}(\chi) = \chi - \mathcal{A} \mathcal{F}(\chi),
\end{equation}
where $\mathcal{A}$ is an approximate inverse of $D \mathcal{F}(\bar{\chi})$.
Suppose that there are constants $Y, Z_1, Z_2 \ge 0$ and $\delta_* > 0$ satisfying
\begin{equation}\label{eq:re8-bounds}
\| \mathcal{A} \mathcal{F}(\bar{\chi}) \| \le Y, \qquad
\| \mathrm{Id} - \mathcal{A} D \mathcal{F}(\bar{\chi}) \| \le Z_1, \qquad
\sup_{\| \chi - \bar{\chi} \| \le \delta_*} \| \mathcal{A} D^2 \mathcal{F}(\chi) \| \le Z_2 ,
\end{equation}
and that there exists $\delta \in (0, \delta_*]$ such that
\begin{equation}\label{eq:re8-radii}
Y + Z_1 \delta + \frac{Z_2}{2} \delta^2 \le \delta, \qquad
Z_1 + Z_2 \delta < 1 .
\end{equation}
Then $\mathcal{T}$ is a contraction of the closed ball of radius $\delta$ centered at $\bar{\chi}$ and, $\mathcal{A}$ being injective, $\mathcal{F}$ has a unique zero in this ball, cf.~\cite[Theorem~3.5 and Corollary~3.6]{CG-AHLM-J}.
The norms and estimates derived in~\cite{CG-AHLM-J} need a few adaptations which would be lengthy to write in full and are thus omitted here.
The code computing the bounds $Y, Z_1, Z_2$ in~\eqref{eq:re8-bounds} and verifying the inequalities~\eqref{eq:re8-radii} can be found at~\cite{CODE}.
In our case, the inequalities~\eqref{eq:re8-radii} hold for all $\delta \in [\delta_{\min}, \delta_*]$, where $\delta_{\min}$ is the smallest root of the polynomial $Y + (Z_1 - 1) \delta + \frac{Z_2}{2} \delta^2$.
Importantly, the zero of $\mathcal{F}$ lies within $\delta_{\min}$ of $\bar{\chi}$ and is unique in the ball of radius $\delta_*$.
Since $\mathcal{F}$ commutes with complex conjugation and $\bar{\chi}$ is real-valued, this zero is real-valued by uniqueness.

The proven zero is therefore a continuous branch of zeros of $F$ parametrized by $\Omega \in [\Omega_{\min}, 3/2]$.
Furthermore, the code also establishes the following two facts.
\begin{enumerate}
\item[(a)] $\varepsilon$ vanishes at a unique $\Omega_{\mathrm{bif}} \in (\Omega_{\min}, 3/2)$, with $\varepsilon < 0$ on $[\Omega_{\min}, \Omega_{\mathrm{bif}})$ and $\varepsilon > 0$ on $(\Omega_{\mathrm{bif}}, 3/2]$.
\item[(b)] At $\Omega = 3/2$, $U^+ + \sqrt{\varepsilon} U^-$ and $U^+ - \sqrt{\varepsilon} U^-$ are the Eight of~\cite{CG-AHLM-J}, put on its side and rescaled, in the frame of $({^x\Gamma_2})^{3/2}$ and $({^y\Gamma_2})^{3/2}$, respectively.
More precisely, $U^+ + \sqrt{\varepsilon}\, U^- = e^{i \frac32 t} \rho(t)$, where $\rho(t) = 2^{2/3} \bigl( E_z, 0, E_y \bigr)(t/2 + \pi)$ is the Eight $E = (0, E_y, E_z)$ of~\cite{CG-AHLM-J}, placed in the plane $xOz$ with its long axis along $Ox$ and rescaled from period $2\pi$ to period $4\pi$.
\end{enumerate}

For (a), we use the analyticity of the branch with respect to $\Omega$, which comes with the choice $\nu_\Omega > 1$.
Indeed, a series whose sequence of coefficients has finite norm~\eqref{eq:re8-ell1} extends analytically in the Bernstein ellipse
\begin{equation}
\mathbb{E}_{\nu_\Omega} = \left\{ \frac{z + z^{-1}}{2} \, : \, z \in \mathbb{C}, \ 1 \le |z| < \nu_\Omega \right\}.
\end{equation}
By Cauchy's integral formula, $\partial_\Omega \varepsilon - \partial_\Omega \bar{\varepsilon}$ is bounded on $[\Omega_{\min}, 3/2]$ in terms of $\delta_{\min}$ and $\nu_\Omega$, see~\cite[Lemma~2.2]{BH}.
With this rigorous control of $\partial_\Omega \varepsilon$, the code checks that, on each cell of a subdivision of $[\Omega_{\min}, 3/2]$, $\varepsilon$ is either negative, or increasing, or positive, with $\varepsilon(\Omega_{\min}) < 0 < \varepsilon(3/2)$.
This yields (a).

For (b), recall that the contraction yields uniqueness of the zero of $F(\,\cdot\,; \Omega)$ in the ball of radius $\delta_*$ centered at $\bar{\chi}(\Omega)$ for each $\Omega \in [\Omega_{\min}, 3/2]$, see~\cite{BH}.
In~\cite[Theorem~3.5]{CG-AHLM-J}, the Eight $E$ is proved to lie within an explicit distance of a numerical approximation $\bar{E}$.
The change of variables in (b) sends $E$ to a zero $\chi_E$ of $F(\,\cdot\,; 3/2)$ with $a > 0$ and $\bar{E}$ to $\bar{\chi}_E$, and we construct $\bar{\chi}$ so that $\bar{\chi}(3/2) = \bar{\chi}_E$.
The code checks that $\| \chi_E - \bar{\chi}(3/2) \| \le \delta_*$, hence $\chi(3/2) = \chi_E$ by uniqueness.

By Proposition~\ref{prop:re8-zeros}, for all $\Omega \in [\Omega_{\mathrm{bif}}, 3/2]$, $U^+ \pm \sqrt{\varepsilon} U^-$ are zeros of $G(\,\cdot\,, \Omega)$, exchanged by $\tau$.
It remains to translate this in terms of the three bodies.
A zero $U$ of $G(\,\cdot\,, \Omega)$ is the position of the first body, and the configuration $\xi = (U, \mathcal{S} U, \mathcal{S}^2 U)$ is a solution of the three-body problem in the frame rotating at $\Omega$.
It is invariant under $s^2$ (choreographic symmetry) by construction, and under $\sigma$ since $\sigma \cdot U = U$; moreover, $s$ acts on it through the action of $\tau$ on $U$.
Hence $U^+ \pm \sqrt{\varepsilon} U^-$ define two relative choreographies with the symmetries $s^2$ and $\sigma$, exchanged by $s$ as described in Proposition~\ref{prop:symmetry_rotGamma2}.
By (b), they are the members of $({^x\Gamma_2})^{3/2}$ and $({^y\Gamma_2})^{3/2}$, which therefore continue down to $\Omega_{\mathrm{bif}}$.
They are distinct for $\Omega > \Omega_{\mathrm{bif}}$ since $\varepsilon > 0$ and $U^- \neq 0$, and they coincide at $\Omega_{\mathrm{bif}}$, where $\varepsilon = 0$, with $U^+(\Omega_{\mathrm{bif}}) \in \mathscr{X}^{+}$, whose symmetry group is the one of $\Gamma_1$.
By (a), this value of $\Omega$ is unique.
\end{proof}

\begin{remark}[Final comments]
\noindent
\begin{itemize}
\item For $\varepsilon < 0$, the amplitude $a$ is imaginary and a zero of $F$ does not correspond to a real solution of $G = 0$.
Such zeros nevertheless appear since the branch needs to be continued slightly past $\varepsilon = 0$, so that the bifurcation lies in the interior of the validated range of $\Omega$.

\item The existence of the $\Gamma_i$ families in~\cite[Theorem~1]{CFM} relies on the non-degeneracy of the Eight, which is verified numerically there.
Their uniqueness is not proved either.
As reported after~\cite[Theorem~1]{CFM}, Chillingworth and Sim\'o indicated how it could be established, and Sim\'o checked the corresponding condition numerically.
Both facts could be made rigorous by a computer-assisted proof.
Strictly speaking, Theorem~\ref{thm:Omega_bif} thus concerns the branches of relative choreographies with the symmetries of $\Gamma_2$ passing through the lazy Eights, which we identify with $({^x\Gamma_2})^{3/2}$ and $({^y\Gamma_2})^{3/2}$.

\item
By the local uniqueness provided by the contraction theorem~\cite{BH}, no other branch of zeros of $F$ crosses the one obtained in the proof above.
This excludes other bifurcations only within our class, namely the $\sigma$-symmetric relative choreographies which are $2\pi$-periodic in the rotating frame.
That being said, there is no evidence suggesting that a scenario more complicated than the one described in this paper occurs.

\end{itemize}
\end{remark}

\section*{Acknowledgments}

R. Calleja was partially supported by UNAM-PAPIIT under grants No. IN 103423 and IN 104725.
O. H\'{e}not was supported by the National Science and Technology Council (NSTC), Taiwan, under grant No. NSTC 115-2115-M-002-001-MY2.
R. Calleja and O. H\'{e}not thank the Observatoire de Paris for its hospitality during visits in which part of this work was carried out.

\end{document}